# Unbiased Estimation of the Fréchet Inception Distance Between Gaussian Feature Distributions

**Leroy Odunlami**

## Abstract

The Fréchet Inception Distance (FID) is widely used to evaluate generative models and is based on modeling feature representations as multivariate Gaussian distributions. Typically, it is evaluated using a plug-in estimator that suffers from finite-sample bias. While bias-reduction methods have been proposed, an exact analytical correction remained unavailable. We address this gap by constructing an exactly unbiased, finite-variance estimator of the squared Wasserstein-2 distance between multivariate Gaussian distributions in dimension $d$ from finite samples of potentially unequal sizes $n, m \geq 2d + 1$. At the Inception embedding dimension $d = 2048$, our numerical experiments show a median bias reduction of more than 99.8% compared to both the plug-in estimator and the older bias-correction method, and a median run time improvement of 7.7 times compared to the latter.

## 1 Introduction

Originally introduced by [1], the Fréchet Inception Distance (FID) has become the de facto standard for evaluating generative image models. It has served as the primary evaluation metric in numerous landmark works, including BigGAN [2], StyleGAN [3], DDPM [4], and Latent Diffusion [5]. Given its widespread adoption, the statistical reliability of FID estimates is of considerable practical importance as claims of state-of-the-art performance are routinely based on reported FID scores. To compute FID, real and generated images are mapped to a feature space using a pretrained Inception network. The resulting point clouds are modeled as Gaussian samples, i.e. we assume there exist two multivariate Gaussian distributions $\mathcal{N}(\mu_1, \Sigma_1)$ and $\mathcal{N}(\mu_2, \Sigma_2)$ from which the point clouds are drawn. FID is then defined as the squared Wasserstein-2 distance between these Gaussian distributions. Under known parameters there exists a closed-form solution for this expression. To estimate the unknown parameters of the Gaussians, the sample means and covariances are then computed from the observed feature vectors. Substituting these empirical estimates into the closed-form expression yields the standard plug-in estimator of FID. Despite its widespread use, this plug-in estimator is heavily biased at lower sample sizes. One source of this bias is the square-root trace $\operatorname{tr} \sqrt{\Sigma_1 \Sigma_2}$, which enters the closed-form solution with a negative sign and is systematically underestimated by the plug-in estimator, thereby inflating the estimated distance. A second source is the squared mean gap, whose expectation exceeds $\|\mu_1 - \mu_2\|^2$ by $\operatorname{tr}(\Sigma_1)/n + \operatorname{tr}(\Sigma_2)/m$. While the latter component is easy to remove, handling the square-root trace is much more involved. The magnitude of this bias depends on the sample sizes, feature dimension, and underlying covariance structure, and can be substantial, in our experiments up to 60%. Although bias-reduction methods have been proposed, cf. Section 3, an exactly unbiased estimator under finite Gaussian sampling has, to the best of our knowledge, remained unavailable.

The validity of FID as a suitable metric has been challenged, cf. Section 3. For example, feature embeddings need not resemble a Gaussian sample in practice [6]. This raises the question, whether FID is the correct tool to support state-of-the-art claims for generative models in the first place. In the current situation, however, the FID estimate is inaccurate even in the scenario where the Gaussianity assumption does hold and all assumptions are met. From a theoretical standpoint, this is highly undesirable. At least if all assumptions are met, it should be possible to obtain reliable estimates. Since FID is the de facto standard and no universal consensus on a better alternative exists, we argue that the two issues should be kept apart: whether FID is conceptually the appropriate way to rank SOTA models, and whether its underlying theory is sound should be treated as different questions. We address the second by developing an exactly unbiased, finite-variance estimator of the squared Wasserstein-2 distance between multivariate Gaussian distributions under finite sampling.

Although motivated by FID, the square-root trace in question appears in many other areas, e.g. quantum physics, optimal transport and signal processing, suggesting applications of our method other than the evaluation of generative image models, cf. Section 3. The remainder of this paper is organized as follows. In Section 2, we formalize the estimation problem mathematically. In Section 3 we give an overview over related literature including existing bias-reduction approaches. We then present our estimation algorithm in Section 4, followed by an experimental validation of the developed theory in Section 5. Finally, we provide a detailed derivation of the proposed estimator in Appendix Section A.

# 2 Problem

Let $P = \mathcal{N}(\mu_1, \Sigma_1), Q = \mathcal{N}(\mu_2, \Sigma_2)$ be two multivariate Gaussian distributions with covariance matrices $\Sigma_1, \Sigma_2 \in \mathbb{R}^{d \times d}$. Their squared Wasserstein-2 distance admits the following closed-form expression, cf. [7] and [8]:

$$W_2^2(P, Q) = \|\mu_1 - \mu_2\|^2 + \operatorname{tr}(\Sigma_1) + \operatorname{tr}(\Sigma_2) - 2 \operatorname{tr} \sqrt{\Sigma_1 \Sigma_2}, \tag{1}$$

where $\sqrt{\cdot}$ denotes the uniquely defined principal root of positive semi-definite matrices. Replacing the unknown parameters with their sample versions leads to the plug-in estimator:

$$\widehat{W}_{2,\text{plug-in}}^2(P, Q) = \|\hat{\mu}_1 - \hat{\mu}_2\|^2 + \operatorname{tr}\left(\hat{\Sigma}_1\right) + \operatorname{tr}\left(\hat{\Sigma}_2\right) - 2 \operatorname{tr} \sqrt{\hat{\Sigma}_1 \hat{\Sigma}_2}, \tag{2}$$

which as explained above is strongly biased for small to moderate sample sizes. The main challenge in unbiased estimation of this squared distance lies in the square-root trace[1] $T(\Sigma_1, \Sigma_2) := \operatorname{tr} \sqrt{\Sigma_1 \Sigma_2}$. Our goal is to construct an exactly unbiased, finite-variance estimator $\hat{T}$ of $T$ from two independent Gaussian samples $X_1, ..., X_n \sim \mathcal{N}(\mu_1, \Sigma_1)$ and $Y_1, ..., Y_m \sim \mathcal{N}(\mu_2, \Sigma_2)$ satisfying $\mathbb{E}\left[\hat{T}\right] = T(\Sigma_1, \Sigma_2)$ and $\operatorname{Var}\left(\hat{T}\right) < \infty$. Since the remaining terms of 1 can be estimated in a bias-free way or easily corrected, such an estimator $\hat{T}$ directly yields an unbiased estimator $\widehat{W}_2^2$ of $W_2^2(P, Q)$ via:

$$\widehat{W}_2^2 = \|\hat{\mu}_1 - \hat{\mu}_2\|^2 + \left(1 - \frac{1}{n}\right) \operatorname{tr}\left(\hat{\Sigma}_1\right) + \left(1 - \frac{1}{m}\right) \operatorname{tr}\left(\hat{\Sigma}_2\right) - 2\hat{T}, \tag{3}$$

[1] Note that strictly speaking, it is more accurate to write $T = \operatorname{tr} \sqrt{\sqrt{\Sigma_1} \Sigma_2 \sqrt{\Sigma_1}}$, as $\Sigma_1 \Sigma_2$ need not be positive definite, but since $\sqrt{\Sigma_1} \Sigma_2 \sqrt{\Sigma_1}$ and $\Sigma_1 \Sigma_2$ have the same eigenvalues and the square-root trace only depends on eigenvalues, it is justified to write $\operatorname{tr} \sqrt{\Sigma_1 \Sigma_2}$ instead.

where $\hat{\mu}_1 = \frac{1}{n} \sum_{i=1}^{n} X_i$ and $\hat{\mu}_2 = \frac{1}{m} \sum_{j=1}^{m} Y_j$ are the sample means, $\hat{\Sigma}_1 = \frac{1}{n-1} \sum_{i=1}^{n} (X_i - \hat{\mu}_1)(X_i - \hat{\mu}_1)^\top$ and $\hat{\Sigma}_2 = \frac{1}{m-1} \sum_{j=1}^{m} (Y_j - \hat{\mu}_2)(Y_j - \hat{\mu}_2)^\top$ are the Bessel-corrected sample covariances, and the factors $1/n$ and $1/m$ correct for $\mathbb{E} \, \|\hat{\mu}_1 - \hat{\mu}_2\|^2 = \|\mu_1 - \mu_2\|^2 + \operatorname{tr}(\Sigma_1)/n + \operatorname{tr}(\Sigma_2)/m$.

The bias vanishes asymptotically. In practice however, e.g. when evaluating a generative model, infinite samples are not available. While the number of generated samples is limited by compute and time, the size of the training dataset may be fixed, with no realistic way to increase it. Deriving a closed-form representation of the bias is extremely involved and barely tractable in dimensions $d > 1$. In the univariate case we can compute

$$\operatorname{Bias}\left(\widehat{W}^2_{2,\text{plug-in}}\right) = \frac{\sigma_1^2}{n} + \frac{\sigma_2^2}{m} + 2\sigma_1\sigma_2 \left[ 1 - \frac{2}{\sqrt{(n-1)(m-1)}} \frac{\Gamma\left(\frac{n}{2}\right)\Gamma\left(\frac{m}{2}\right)}{\Gamma\left(\frac{n-1}{2}\right)\Gamma\left(\frac{m-1}{2}\right)} \right], \tag{4}$$

where $\sigma_1, \sigma_2$ denote the population standard deviations and $n, m$ the respective sample sizes. For $d \geq 2$, the computation is much more complicated and leads to infinite series of special functions even in benign sub cases. These representations are neither efficient to implement nor particularly insightful, wherefore we refrain from detailing them here. We will now give a short overview over related literature.

# 3 Related Work

FID was introduced by [1] in 2017. Many landmark models, including BigGAN [2], StyleGAN [3], DDPM [4] and Latent Diffusion [5], report it, contributing to its adoption as the de facto standard for evaluating generative image models. It was also used to establish that diffusion models outperform GANs on ImageNet [9].

Early on, the metric has been criticized on several grounds. [10] note that its estimator is biased, and [11] show that the bias depends on the model being evaluated, so that rankings can reflect the bias rather than quality. [12] show that low-level preprocessing such as image resizing changes FID considerably, and [13] find that Inception-based metrics disagree with human raters and unfairly penalize diffusion models. [6] additionally criticize the Gaussianity assumption and the poor sample complexity. Alternatives replace the metric or the embedding: the Kernel Inception Distance [10] and CMMD [6] are MMD-based and make no Gaussianity assumption, and [13] advocate DINOv2 features.

The abovementioned bias, which our method deals with, has already been addressed directly in several works. [11] evaluate FID at several sample sizes and extrapolate to the infinite-sample limit ($\text{FID}_\infty$). [14] estimate the $W_2$ distance between centered Gaussians using random matrix theory and prove consistency when $d$ grows proportionally to the sample sizes. Their analysis assumes zero-mean samples, so it does not cover unknown means, and finite-sample unbiasedness is not established. [15] study the setting in which one of the two Gaussians is known. They show that the plug-in estimator needs about $d^2$ samples and propose debiasing methods, based on higher-order extrapolation and on a Taylor-expansion-based algorithm, that reduce the sample complexity. [10] argue that no estimator of the FID is unbiased for all distributions. We focus on the case, where both Gaussians have unknown parameters.

The estimation problem also arises outside the evaluation of generative models. Examples include pure statistics, for the dependence estimation between random vectors [16], quantum physics, for the fidelity estimation between quantum states [17], and the biomedical domain, for EEG and fMRI signal processing [18] and even the engineering of brain-computer interfaces [19]. We hope that our method will also be useful in some of these other areas.

# 4 Main Results

**Input:** $x_1, ..., x_n$ and $y_1, ..., y_m \in \mathbb{R}^d$ with $n, m \geq 2d + 1$.
**Output:** $\widehat{W}_2^2$.

**Algorithm:**

1. $p \leftarrow \lfloor (n-1)/2 \rfloor$, $q \leftarrow \lfloor (m-1)/2 \rfloor$.
2. $\xi_k \leftarrow (x_1 + ... + x_k - k x_{k+1})/\sqrt{k(k+1)}$ for $k = 1, ..., n-1$,
   $\eta_k \leftarrow (y_1 + ... + y_k - k y_{k+1})/\sqrt{k(k+1)}$ for $k = 1, ..., m-1$.
3. $z_k \leftarrow (\xi_{2k-1} + \mathrm{i}\xi_{2k})/\sqrt{2}$ for $k = 1, ..., p$,
   $w_k \leftarrow (\eta_{2k-1} + \mathrm{i}\eta_{2k})/\sqrt{2}$ for $k = 1, ..., q$.
4. $S_1 \leftarrow 1/p \sum_{k=1}^p z_k z_k^*$, $S_2 \leftarrow 1/q \sum_{k=1}^q w_k w_k^*$.
5. $L \leftarrow S_2^{1/2}$ (alternatively $L \leftarrow \mathrm{Cholesky}(S_2)$ if $\Sigma_2$ is pos. definite)
6. $H \leftarrow L^* S_1 L, \quad \lambda \leftarrow \mathrm{eig}(H)$.
7. Draw $U \sim \mathrm{Haar}(\mathrm{U}(d))$,
8. $(Q, R) \leftarrow \text{QR-decomp}\left(\mathrm{diag}\left(\sqrt{\lambda}\right) U\right)$,
9. $\ell_j \leftarrow |R_{jj}|$ for $j = 1, ..., d$.
10. $c_j \leftarrow \frac{\Gamma(j-1/2)\Gamma(d-j+3/2)}{\Gamma(1/2)\Gamma(j)\Gamma(3/2)\Gamma(d-j+1)}$ for $j = 1, ..., d$.
11. $\gamma_{r,j} \leftarrow \frac{1}{\sqrt{r}} \Gamma(r-j+3/2)/\Gamma(r-j+1)$ for $r \in \{p, q\}$ and $j = 1, ..., d$.
12. $a_j \leftarrow 1/(\gamma_{p,j}\gamma_{q,j})$ for $j = 1, ..., d$.
13. $\hat{T} \leftarrow \sum_{i=1}^d \sqrt{\lambda_i} + \sum_{j=1}^d c_j (a_j - 1)\ell_j$.
14. $\hat{\mu}_1 \leftarrow \frac{1}{n}\sum_i x_i, \quad \hat{\Sigma}_1 \leftarrow \frac{1}{n-1}\sum_i (x_i - \hat{\mu}_1)(x_i - \hat{\mu}_1)^\top$,
    $\hat{\mu}_2 \leftarrow \frac{1}{m}\sum_j y_j, \quad \hat{\Sigma}_2 \leftarrow \frac{1}{m-1}\sum_j (y_j - \hat{\mu}_2)(y_j - \hat{\mu}_2)^\top$.
15. **Return** $\|\hat{\mu}_1 - \hat{\mu}_2\|^2 - \mathrm{tr}\,\hat{\Sigma}_1/n - \mathrm{tr}\,\hat{\Sigma}_2/m + \mathrm{tr}\,\hat{\Sigma}_1 + \mathrm{tr}\,\hat{\Sigma}_2 - 2\hat{T}$.

Algorithm 1: Unbiased estimator $\widehat{W}_2^2$ of the Gaussian squared Wasserstein-2 distance.

Let $P = \mathcal{N}(\mu_1, \Sigma_1), Q = \mathcal{N}(\mu_2, \Sigma_2)$. Consider samples $X_1, ..., X_n \overset{\text{i.i.d.}}{\sim} P$ and $Y_1, ..., Y_m \overset{\text{i.i.d.}}{\sim} Q$, independent of each other, where $n, m \geq 2d + 1$ and $p = \lfloor (n-1)/2 \rfloor$, $q = \lfloor (m-1)/2 \rfloor$ throughout. Also, let $\hat{\mu}_i$ and $\hat{\Sigma}_i$ be the sample means and Bessel-corrected sample covariances of the two samples.

**Definition 4.1.** (Estimator of $W_2^2$): *Let $\hat{T}$ be the estimator of $T$ defined below in Definition 4.7. We define*

$$\widehat{W}_2^2 = \|\hat{\mu}_1 - \hat{\mu}_2\|^2 + \left(1 - \frac{1}{n}\right)\mathrm{tr}\left(\hat{\Sigma}_1\right) + \left(1 - \frac{1}{m}\right)\mathrm{tr}\left(\hat{\Sigma}_2\right) - 2\hat{T}, \tag{1}$$

**Theorem 4.2.** (Unbiasedness): *The estimator is bias-free:* $\mathbb{E}\left[\widehat{W}_2^2\right] = W_2^2(P, Q)$.

**Theorem 4.3.** (Variance): *Write $\nu = 1/p + 1/q$, $\delta = \mu_1 - \mu_2$ and $\Sigma_\Delta = \Sigma_1/n + \Sigma_2/m$. Then*

$$
\begin{aligned}
\mathrm{Var}\left(\widehat{W}_2^2\right)^{1/2} \leq \sqrt{2\,\mathrm{tr}(\Sigma_\Delta^2) + 4\delta^T \Sigma_\Delta \delta} + \sqrt{2\,\mathrm{tr}(\Sigma_1^2)/n} + \sqrt{2\,\mathrm{tr}(\Sigma_2^2)/m} \\
+ 2\sqrt{\mathrm{tr}(\Sigma_1 \Sigma_2)}\left(\sqrt{\nu/2} + \left(d^{3/2}/2 + d\right)\nu\right).
\end{aligned}
\tag{2}
$$

**Theorem 4.4.** (Consistency and rate of convergence): *We have that $\mathrm{Var}\left(\widehat{W}_2^2\right) \lesssim 1/n + 1/m$, where $\lesssim$ hides a constant depending only on $d$, $\|\delta\|$, $\|\Sigma_1\|$ and $\|\Sigma_2\|$. In particular, $\widehat{W}_2^2 \to W_2^2(P, Q)$ in $L^2$ at rate $\sqrt{1/n + 1/m}$ as $n, m \to \infty$.*

**Definition 4.5.** (Coefficients): *For integers $p, q \geq d$, $r \in \{p, q\}$ and $j = 1, ..., d$ let*

$$
c_j = \frac{\Gamma\left(j - \frac{1}{2}\right)}{\Gamma\left(\frac{1}{2}\right)\Gamma(j)} \frac{\Gamma\left(d - j + \frac{3}{2}\right)}{\Gamma\left(\frac{3}{2}\right)\Gamma(d - j + 1)}, \quad \gamma_{r,j} = \frac{1}{\sqrt{r}} \frac{\Gamma\left(r - j + \frac{3}{2}\right)}{\Gamma(r - j + 1)}, \quad a_j = \frac{1}{\gamma_{p,j}\gamma_{q,j}}. \tag{4.4}
$$

**Definition 4.6.** (Complex sample covariances): *Let $p = \left\lfloor \frac{n-1}{2} \right\rfloor$ and $q = \left\lfloor \frac{m-1}{2} \right\rfloor$ with $p, q \geq d$. We define $S_1 = \frac{1}{p} \sum_{k=1}^{p} z_k z_k^*$, $S_2 = \frac{1}{q} \sum_{k=1}^{q} w_k w_k^*$, where $z_k = (\xi_{2k-1} + \mathrm{i}\xi_{2k})/\sqrt{2}$ and $w_k = (\eta_{2k-1} + \mathrm{i}\eta_{2k})/\sqrt{2}$, pair up the transformed variables (Helmert contrasts) $\xi_k = (X_1 + ... + X_k - kX_{k+1})/\sqrt{k(k+1)}$, $(k = 1, ..., n-1)$, of independent samples $X_1, ..., X_n \sim \mathcal{N}(\mu_1, \Sigma_1)$, and $\eta_k$ is defined analogously from $Y_1, ..., Y_m \sim \mathcal{N}(\mu_2, \Sigma_2)$.*

**Definition 4.7.** (Unbiased estimator of $T$): *Let $S_1, S_2$ be as in Definition 4.6, let $L = S_2^{1/2}$ (any $L$ with $LL^* = S_2$ gives the same distribution of $\hat{T}$, e.g. the Cholesky factor if $S_2$ is positive definite), and let $H = L^* S_1 L$ with eigenvalues $\lambda_1, ..., \lambda_d \geq 0$. Let $U$ be Haar distributed on $\mathrm{U}(d)$, independent of the data, let $\mathrm{diag}\left(\sqrt{\lambda}\right)U = QR$ be a QR decomposition, and let $\ell_j = |R_{jj}|$. With $c_j, a_j$ from Definition 4.5, the estimator is $\hat{T} = \mathrm{tr}\left(H^{1/2}\right) + \sum_{j=1}^{d} c_j (a_j - 1)\ell_j$.*

***Remark* 4.8.** Averaging $\hat{T}$ over several independent draws of $U$ on the same data preserves unbiasedness and reduces the variance due to the rotation. If $\mu_1, \mu_2$ are known, one may use $X_i - \mu_1$, $Y_i - \mu_2$ directly, which gives $p = \left\lfloor \frac{n}{2} \right\rfloor$, $q = \left\lfloor \frac{m}{2} \right\rfloor$.

***Remark* 4.9.** (Variance reduction): The estimator $\hat{T}_0 = \sum_{j=1}^{d} c_j a_j \ell_j$ is also unbiased for $T(\Sigma_1, \Sigma_2)$. The $-1$ in $(a_j - 1)$ in Definition 4.7 only serves variance reduction, cf. Section A.5.

# 5 Experiments

We ran 3 experiments to validate our results. The first considers the pure estimation problem without reference to FID: we run numerical simulations on data drawn from Gaussians, where the true $W_2^2$ is known. In the other two experiments, we study the behavior of FID on real data. We use two datasets based on ImageNet [20] and evaluate the three estimators on their Inception embeddings.

## 5.1 Experiment 1: Numerical simulation

**Setup.** For each $d = 2^k$ for $k = 4, 5, ..., 11$ we draw 10 parameter sets. Each set consists of two covariances $\Sigma_i = c_i Q_i \,\mathrm{diag}(\lambda) Q_i^\top$ with $\lambda_j \sim \mathrm{U}(0, 1)$, $c_i \sim \mathrm{U}[0, 100]$ and Haar-distributed $Q_i$, and two means with $\mu_1 = 0$ and $\|\mu_2\|^2 \sim \mathrm{U}[0, 100]$ in a random direction. For ten log-spaced sample sizes $n = m$ from 4097 to 50000 we draw 50 fresh pairs of samples and compute three estimators: the plug-in estimator, $\mathrm{FID}_\infty$ and $\widehat{W}_2^2$ with a single Haar-distributed rotation $U$ per estimate (Algorithm 1). The error is the estimate minus the true $W_2^2$. We report the mean error (bias) and the standard deviation (SD) over the 50 repetitions, and show the median and interquartile range across the 10 parameter sets. For $\mathrm{FID}_\infty$ we deviate from the official code in one point: it fits subsets of the generated sample with at least 5000 points, which is impossible for $n = 4097$. For this sample size we use subsets with at least 2049 points instead. All other settings are as in the official code.

**Bias reduction** Figure 1 shows the bias of the three estimators for $d = 2048$ as a function of $n$ (left) and for $n = 50000$ as a function of $d$ (right). Across all tested configurations, $\widehat{W}_2^2$ has virtually no bias: relative to the true $W_2^2$, the median over the 10 parameter sets is at most 0.11%, and the largest single parameter set reaches 0.42%. In the median over the 10 parameter sets, the plug-in estimator and $\mathrm{FID}_\infty$ are off by up to 60% and 27% respectively (reached at $d = 2048$ and $n = 4097$). At $d = 2048$, the dimension of the Inception features, the bias reduction $1 - |b_{\text{ours}}|/|b_{\text{baseline}}|$ has a median of 99.95% against the plug-in estimator and 99.89% against $\mathrm{FID}_\infty$ over all sample sizes and parameter sets, and our estimator has the smaller absolute bias in all 100 settings. Their bias decays with $n$ and grows with $d$, while that of $\widehat{W}_2^2$ stays near zero.

**Variance** The SD of $\widehat{W}_2^2$ is close to that of the plug-in estimator (median ratio 1.00, at most 15% larger) and lower than that of $\mathrm{FID}_\infty$ in 98% of the tested configurations (median ratio 0.91). Details are in Table 3 and Figure 5.

**Runtime and memory.** We measured the runtime of all three estimators for $d \in \{16, 64, 256, 1024, 2048\}$ and $n \in \{5000, 10000, 50000\}$ on 8 cores of AMD EPYC 7352 nodes, using the median of 10 repetitions. For $\mathrm{FID}_\infty$ we used a minimum subset size[2] of $n/10$, that is 500, 1000 and 5000. Our estimator is $3.2\times$ to $31\times$ slower than the plug-in estimator, and $2.5\times$ to $24\times$ faster than $\mathrm{FID}_\infty$ on this grid. To see the dependence on $n$ at $d = 2048$, we repeated the measurement for 12 sample sizes from 4097 to 50000 (Table 2). There, our estimator is $2.5\times$ to $10.6\times$ faster than $\mathrm{FID}_\infty$ (median $7.7\times$) and $3.0\times$ to $7.4\times$ slower than the plug-in estimator. The advantage over $\mathrm{FID}_\infty$ shrinks as $n$ grows. Its peak memory, including the loaded data, is $1.8\times$ that of the plug-in estimator and similar to that of $\mathrm{FID}_\infty$ for $n \leq 10000$. At $n = 50000$ and $d = 2048$ it is 4.8 GiB, compared with 3.3 GiB for $\mathrm{FID}_\infty$ and 2.6 GiB for the plug-in estimator. All runtimes are listed in Table 1 and shown relative to the plug-in estimator in Figure 4.

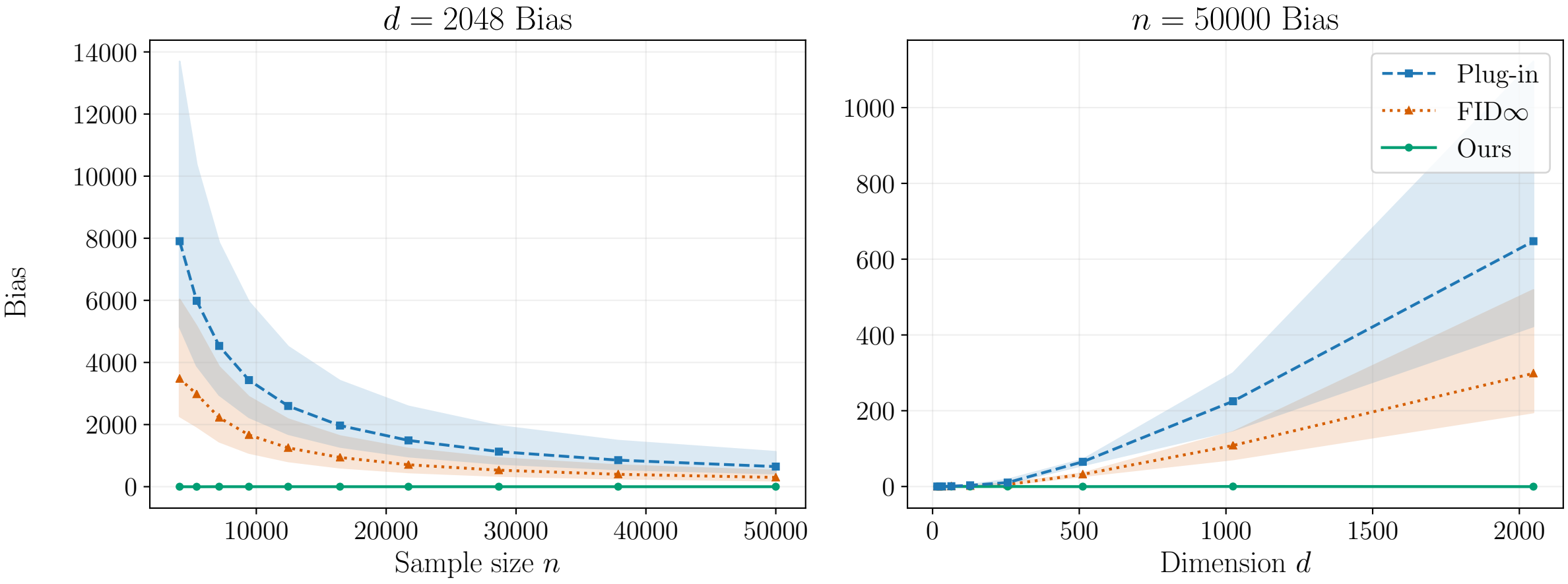

Figure 1: Bias against $n$ for $d = 2048$ (left) and against $d$ for $n = 50000$ (right). Lines show the median and bands the interquartile range over the 10 parameter sets.

[2] The minimum subset size is the smallest of the subsets on which $\mathrm{FID}_\infty$ evaluates the plug-in FID before extrapolating. The reference implementation uses 5000 for $n = 50000$, i.e. 10% of the samples. We keep this proportion for every $n$.

## 5.2 Experiment 2: Rank comparison for semantically matched images

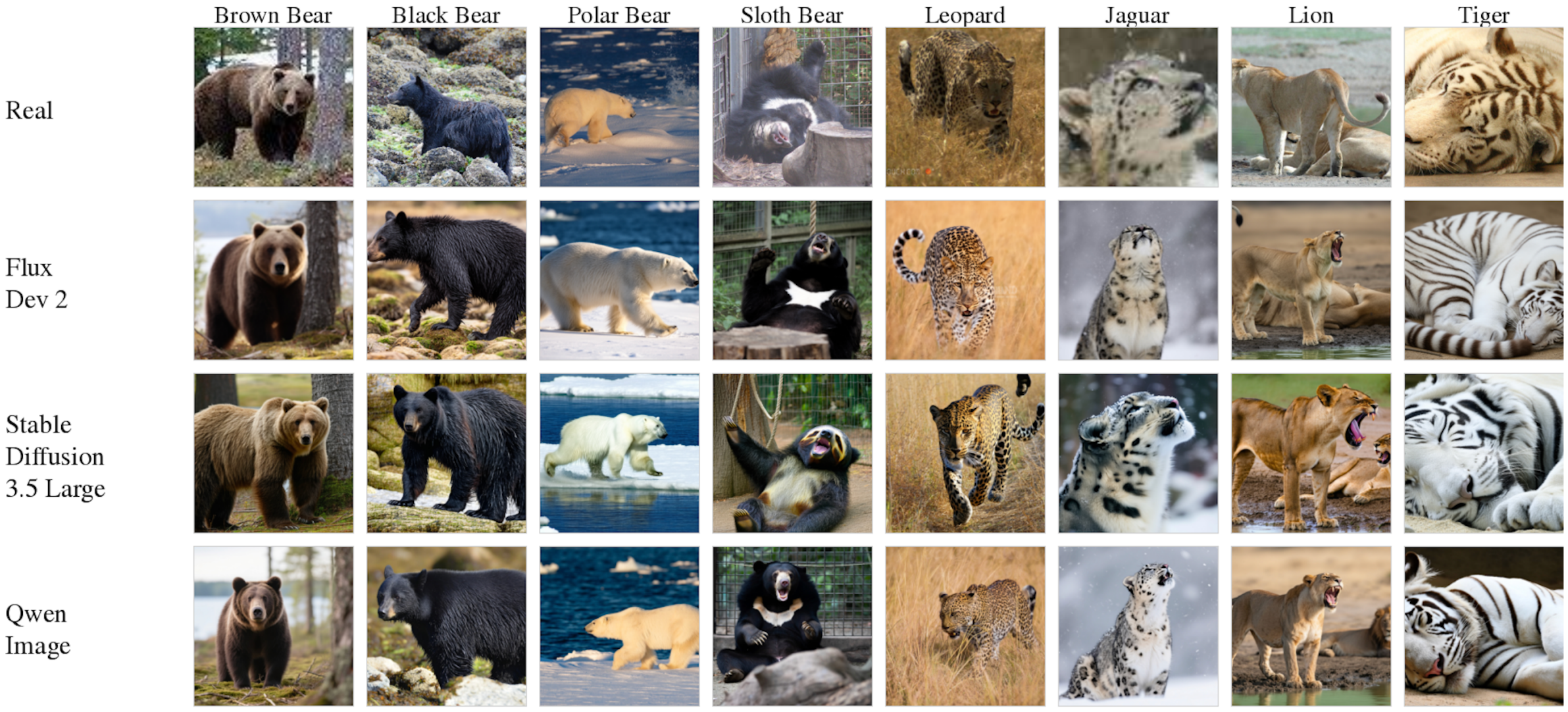

Figure 2: Examples of real and semantically matched generated images

**Dataset.** We use a balanced ImageNet subset with eight subclasses: brown bear, American black bear, polar bear, sloth bear, leopard, jaguar, lion, and tiger. Each subclass contains 1,350 real images across the training and validation splits. We pool all subclasses to form a common reference of 10,800 real images. Each of the three generators, FLUX.2 Dev, Qwen-Image, and Stable Diffusion 3.5 Large, contributes 10,800 corresponding generated images, one per real image, each generated from a caption of that real image, obtained from the vision-language model Qwen3-VL-8B-Instruct, so that the content of real and generated images are closely matched.

**Setup.** We extract 2,048-dimensional features from the final global average pooling layer of torchvision Inception-v3 with ImageNet-1K V1 weights. Images are resized to 342 pixels on the shorter side (bilinear interpolation), center-cropped to $299 \times 299$, and normalized with the ImageNet channel means $(0.485, 0.456, 0.406)$ and standard deviations $(0.229, 0.224, 0.225)$. We rank the generators by increasing FID using the plug-in estimator, $\mathrm{FID}_\infty$, and our estimator. To compute $\mathrm{FID}_\infty$, we evaluate plug-in FID at 15 generated sample sizes from 5,000 to 10,800, using all 10,800 real images each time. We use one Haar rotation per estimate for our method.

**Rank agreement.** All three estimators rank Qwen-Image first, FLUX.2 Dev second, and Stable Diffusion 3.5 Large third. In that order, the plug-in scores are 9.81, 13.47, and 24.19. The $\mathrm{FID}_\infty$ scores are 8.80, 12.58, and 23.18, and our estimates are 8.56, 12.34, and 23.15. Kendall's $\tau_b$ and Spearman's $\rho$ are both 1 for every estimator pair.

### 5.3 Experiment 3: Large scale rank comparison for 25 generators

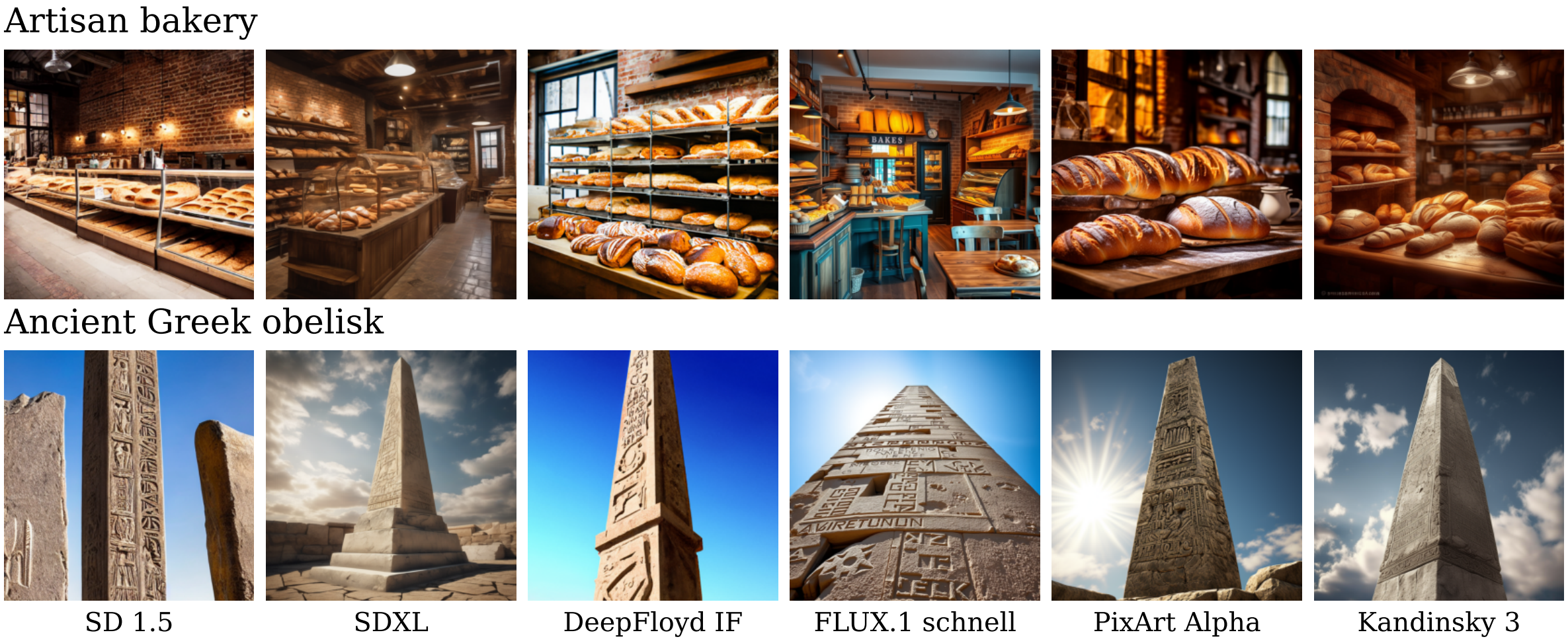

Figure 3: Example images from the DRAGON dataset

While the dataset of semantically matched images ensures a fair comparison, it contains only 3 generators. To check whether the finding holds for a larger and more diverse set of generators, we ran the following experiment.

**Dataset.** We use the ExtraLarge training split of DRAGON [21], which contains 2.5 million synthetic images from 25 text-to-image diffusion models, including Stable Diffusion XL, Stable Diffusion 3, DeepFloyd IF, and FLUX.1 schnell. The dataset authors used each of the 1,000 ImageNet class labels as the subject of a prompt, then used the Phi-3 language model to expand the label into a detailed scene description. For example, training prompts describe an artisan bakery with fresh bread and warm lighting, or an ancient Greek obelisk photographed under a bright sky with strong shadows. Each generator produced 100 training images per class from the same class-specific prompt. Our common real reference is the full ImageNet validation split, with 50,000 photographs and 50 per class.

**Setup.** For each class, we sample 50 DRAGON training images without replacement. This yields 50,000 images per generator with the same class balance as the real reference. We extract 2,048-dimensional global average-pool features with the same Inception-v3 weights and preprocessing as in Experiment 2 and rank generators by increasing estimated FID. We compare the plug-in estimator, $\text{FID}_\infty$, and our estimator. To compute $\text{FID}_\infty$, we evaluate plug-in FID at 15 generated sample sizes from 5,000 to 50,000, using all 50,000 real images each time. We then extrapolate to an infinite generated sample size. We use one Haar rotation per estimate for our method.

**Rank agreement.** The plug-in and proposed estimators give identical rankings. Compared with either, $\text{FID}_\infty$ reverses 4 of 300 pairwise orderings (Kendall's $\tau_b = 0.9733$, Spearman's $\rho = 0.9969$). All three select the same top five, but $\text{FID}_\infty$ ranks Stable Diffusion 1.5 first, while the other two rank DeepFloyd IF first.

Summing up, our estimator and the plug-in estimator rank all 25 generators identically, so in this experiment the finite-sample bias does not change the ordering. The benefit of our estimator is therefore not a different ranking, but absolute values that do not depend on the sample size in expectation, so that they can be compared across studies that use different sample sizes.

# 6 Conclusion

We constructed an exactly unbiased, finite-variance estimator of the squared Wasserstein-2 distance between two Gaussian distributions from samples of possibly different sizes $n, m \geq 2d + 1$. The key step is to split the square-root trace $\operatorname{tr} \sqrt{\Sigma_1 \Sigma_2}$ into components that sample covariances rescale by known factors, which can then be undone exactly, cf. Section A. In Gaussian simulations with dimensions up to 2048, our estimator shows virtually no bias, while the plug-in estimator and $\mathrm{FID}_\infty$ are strongly biased. Since the same square-root trace appears in other fields, the estimator may also be useful beyond the evaluation of generative models.

**Acknowledgement**

The research leading to these results is funded by the German Federal Ministry for Economic Affairs and Energy within the project “NXT GEN AI METHODS – Generative Methoden für Perzeption, Prädiktion und Planung“. The authors would like to thank the consortium for the successful cooperation.

# A Derivation

We will now give a detailed derivation of the estimator. We try to keep the proofs largely self-contained. First, let’s motivate our method. In one dimension, if $s^2$ is the sample variance of $r$ independent Gaussian observations, then $\mathbb{E}[s] = \gamma_r \sigma$ for a constant $\gamma_r = \sqrt{\frac{2}{r-1}} \Gamma\left(\frac{r}{2}\right) / \Gamma\left(\frac{r-1}{2}\right)$ that depends only on $r$. Hence, $s/\gamma_r$ is an unbiased estimator of $\sigma$. Our construction is a matrix analogue of this principle. The difficulty is that $\mathrm{tr}\left(C^{1/2}\right)$ is not rescaled by a single factor when $C$ is replaced by a sample covariance. Instead, different parts of it are rescaled by different factors. We therefore decompose the square-root trace into $d$ components $\psi_1, ..., \psi_d$ with $\sum_j \psi_j = \mathrm{tr}\left(C^{1/2}\right)$, where each component is rescaled by its own factor $\gamma_{r,j}$ in expectation. Dividing the $j$-th component by its factor and summing then gives an unbiased estimator. The components are spherical functions of $\mathrm{GL}(d, \mathbb{C})$, which is why we will transform the problem into the complex domain. The results about $\widehat{W}_2^2$ essentially reduce to the following two statements about the square-root trace estimator $\hat{T}$ (Definition 4.7):

**Proposition 1.1.** (Estimator of $T$): *Let $\hat{T}$ be the estimator of Definition 4.7. Then*

$$\mathbb{E}\left[\hat{T}\right] = T(\Sigma_1, \Sigma_2). \tag{1}$$

**Proposition 1.2.** (Variance of the estimator of $T$): *Let $\nu = 1/p + 1/q$. The estimator $\hat{T}$ has finite variance*

$$\begin{aligned} \mathrm{Var}\left(\hat{T}\right) &\leq \mathrm{tr}(\Sigma_1 \Sigma_2) \left(\sqrt{\nu/2} + \left(d^{3/2}/2 + d\right)\nu\right)^2 \\ &\leq 8d^3 \|\Sigma_1\| \|\Sigma_2\| \nu. \end{aligned} \tag{2}$$

The bound on the variance is not tight. Our derivation of these two propositions works as follows: First, we pair the real observations up into standard complex Gaussian sample covariances, allowing to rewrite the matrices as conjugated Wishart matrices. (Lemma 1.3). We then define the components and show that they sum to the square-root trace (Definition 1.4, Lemma 1.10). Next, we show that replacing a covariance matrix by a sample covariance rescales each component, in expectation, by $\gamma_{r,j}$ (Lemma 1.12). Since we are dealing with two different distribution $P$ and $Q$, this step needs to be repeated once (Lemma 1.13). Finally, the weights $a_j = 1/\left(\gamma_{p,j} \gamma_{q,j}\right)$ undo both factors, which proves Proposition 1.1.

## A.1 Unbiasedness of $\hat{T}$

In this section and in the proofs of Proposition 1.1 and Proposition 1.2 we first assume that $\Sigma_1$ and $\Sigma_2$ are positive definite; the general case is treated in Section A.3. We begin with the reduction to complex Wishart matrices. A complex random variable is *standard complex Gaussian* if its real and imaginary parts are independent $\mathcal{N}\left(0, \frac{1}{2}\right)$.

**Lemma 1.3.** (Rewriting the sample covariances): *Let $p, q \geq d$. Then*

$$S_1 = \Sigma_1^{1/2} W_1 \Sigma_1^{1/2}, \quad S_2 = \Sigma_2^{1/2} W_2 \Sigma_2^{1/2}, \quad W_1 = \frac{1}{p} G_1 G_1^*, \quad W_2 = \frac{1}{q} G_2 G_2^*, \tag{3}$$

*where $G_1 \in \mathbb{C}^{d \times p}$ and $G_2 \in \mathbb{C}^{d \times q}$ are independent matrices with independent standard complex Gaussian entries. The matrices $W_i$ satisfy $\mathbb{E}\ W_i = I$, are positive definite almost surely, and are invariant in distribution under rotations: for every fixed unitary $O$, $O W_i O^*$ has the same distribution as $W_i$.*

*Proof.* By construction (Definition 4.6), $\xi_1, ..., \xi_{n-1}$ are i.i.d. according to $\mathcal{N}_d(0, \Sigma_1)$, cf. Lemma 1.24. Thus, $g_k = \Sigma_1^{-1/2} \xi_k \overset{\text{iid}}{\sim} \mathcal{N}_d(0, I_d)$. Hence $z_k = \Sigma_1^{1/2} \tilde{g}_k$, where $\tilde{g}_k = (g_{2k-1} + \mathrm{i} g_{2k})/\sqrt{2}$ has independent standard complex Gaussian entries. Let $G_1$ have columns $\tilde{g}_1, ..., \tilde{g}_p$. Then $\sum_{k=1}^p z_k z_k^* = ZZ^*$ for $Z = (z_1, ..., z_p) = \Sigma_1^{1/2} G_1$ and $S_1 = \frac{1}{p} ZZ^* = \Sigma_1^{1/2} \left(\frac{1}{p} G_1 G_1^*\right) \Sigma_1^{1/2}$. The same argument applies to $S_2$, and $G_1, G_2$ are independent because the two samples are.

Write $\tilde{g}_k = (u_1, ..., u_d)^T$ with $u_r = \alpha_r + \mathrm{i}\beta_r$, where $\alpha_r, \beta_r$ are independent $\mathcal{N}(0, 1/2)$. Then $\mathbb{E}[u_r \overline{u_r}] = \mathbb{E}[\alpha_r^2 + \beta_r^2] = 1/2 + 1/2 = 1$, and for $r \neq s$, $\mathbb{E}[u_r \overline{u_s}] = \mathbb{E}[u_r] \overline{\mathbb{E}[u_s]} = 0$ by independence. Hence $\mathbb{E}[\tilde{g}_k \tilde{g}_k^*] = I$, and $\mathbb{E}\ W_1 = \frac{1}{p} \sum_{k=1}^p \mathbb{E}[\tilde{g}_k \tilde{g}_k^*] = I$.

For $p \geq d$, $G_1$ has full rank almost surely: each column $\tilde{g}_j$ is independent of the earlier ones and has a Lebesgue density on $\mathbb{C}^d$, so it lies in the span of the earlier columns with probability zero, because that span is a proper subspace and hence a Lebesgue null set. For $x \neq 0$, $x^* W_1 x = \frac{1}{p} \|G_1^* x\|^2 > 0$, since $G_1^*$ has full column rank and hence trivial kernel. Thus $W_1$ is positive definite. Finally, the real and imaginary parts of $\tilde{g}_k$ are $2d$ independent $\mathcal{N}(0, 1/2)$ variables, each with density $\pi^{-1/2} e^{-t^2}$. Multiplying these densities, $\tilde{g}_k$ has density $\pi^{-d} \exp\left(-\sum_{r=1}^d (\alpha_r^2 + \beta_r^2)\right) = \pi^{-d} e^{-\|u\|^2}$ on $\mathbb{C}^d \simeq \mathbb{R}^{2d}$. This depends only on $\|u\|$ and under $\mathbb{C}^d \simeq \mathbb{R}^{2d}$ a unitary $O$ is an orthogonal map of $\mathbb{R}^{2d}$, so $O\tilde{g}_k$ has the same distribution as $\tilde{g}_k$. The columns $O\tilde{g}_k$ of $OG_1$ are independent, each with the same density as $\tilde{g}_k$. So the density of $OG_1$ is the product of the column densities, which is also the density of $G_1$. Hence $OG_1$ has the same distribution as $G_1$, and so $OW_1O^* = \frac{1}{p} (OG_1)(OG_1)^*$ has the same distribution as $W_1$. $\square$

Next, we define the components. For a positive-definite Hermitian $K \in \mathbb{C}^{d \times d}$, let $K = \Lambda\Lambda^*$ be its Cholesky factorization, with $\Lambda$ lower triangular with positive diagonal, and write $\delta_j(K) = \Lambda_{jj}$. Let $\Delta_k(K)$ denote the determinant of the leading $k \times k$ block of $K$. Since $\Lambda$ is lower triangular, this block equals $\Lambda_k \Lambda_k^*$, where $\Lambda_k$ is the leading $k \times k$ block of $\Lambda$, so $\Delta_k(K) = |\det \Lambda_k|^2 = \prod_{i \leq k} \Lambda_{ii}^2$. With $\Delta_0(K) = 1$,

$$\delta_j(K)^2 = \frac{\Delta_j(K)}{\Delta_{j-1}(K)}. \tag{1.5}$$

In particular, $\delta_j$ is a positive, continuous function of $K$.

**Definition 1.4.** (Components): *For $j = 1, ..., d$ and positive-definite Hermitian $K$, let*

$$\varphi_j(K) = \mathbb{E}_V \left[\delta_j(V^* K V)\right], \tag{6}$$

*where $V \in \mathrm{U}(d)$ is Haar distributed (uniformly random). The components are $\psi_j = c_j \varphi_j$, with $c_j$ from Equation (4.4).*

**Lemma 1.5.** (Basic properties): *$\varphi_j(K)$ depends only on the eigenvalues $\lambda(K)$, so we also write $\varphi_j(\lambda)$ and $\psi_j(\lambda)$. As functions of positive $\lambda \in \mathbb{R}^d$, both are continuous and positive, and $\varphi_j(1, ..., 1) = 1$.*

*Proof.* Write $K = QDQ^*$ with $Q$ unitary and $D = \operatorname{diag}(\lambda(K))$. Then $V^*KV = (Q^*V)^* D (Q^*V)$. By left invariance of Haar measure, $Q^*V$ has the same distribution as $V$, so $\varphi_j(K) = \varphi_j(D)$.

The map $f(\lambda, V) = \delta_j(V^* \operatorname{diag}(\lambda) V)$ is continuous: the entries of $V^* \operatorname{diag}(\lambda) V$ are polynomials in $\lambda$ and the entries of $V$, the leading principal minors $\Delta_k$ are polynomials in these entries and positive, and $f^2 = \Delta_j / \Delta_{j-1}$ by (1.5). Let $\mathcal{K}$ be a compact set of positive $\lambda$. Then $\mathcal{K} \times \mathrm{U}(d)$ is compact, so $f$ is uniformly continuous there. Given $\varepsilon > 0$, there is $\eta > 0$ such that $\|\lambda - \lambda'\| < \eta$ implies $|f(\lambda, V) - f(\lambda', V)| < \varepsilon$ for all $V \in \mathrm{U}(d)$. For such $\lambda, \lambda'$,

$$\left|\varphi_j(\lambda) - \varphi_j(\lambda')\right| \leq \mathbb{E}_V |f(\lambda, V) - f(\lambda', V)| \leq \varepsilon, \tag{7}$$

since the integrand is bounded by $\varepsilon$ and Haar measure is a probability measure. Hence $\varphi_j$ is continuous on $\mathcal{K}$, and every positive $\lambda$ lies in such a $\mathcal{K}$. Positivity follows from $\delta_j > 0$. Finally, $\varphi_j(1, ..., 1) = 1$ because $\delta_j(V^* I V) = \delta_j(I) = 1$ for every $V$. $\square$

To show that the components sum to the square-root trace (Lemma 1.10), we need an explicit formula for them. We obtain it in Lemma 1.9 by identifying the $\varphi_j$ as spherical functions (Lemma 1.8), for which such a formula is known, and determining the normalizing constant (Lemma 1.6). Let $\rho = (d-1, d-2, ..., 0)$, let $e_j$ be the $j$-th unit vector, and for an exponent vector $s$ and positive $\lambda$ let $A_s(\lambda) = \det\left[\lambda_i^{s_k}\right]_{i,k=1}^d$, which is a generalized Vandermonde determinant.

**Lemma 1.6.** (Limit at the identity): *Let $s = \rho + \frac{1}{2} e_j$ and, for $x > 0$, $x^\rho = \left(x^{d-1}, ..., x, 1\right)$. Then $A_\rho(x^\rho) \neq 0$ for $x \neq 1$, and $\lim_{x \to 1} A_s(x^\rho) / A_\rho(x^\rho) = c_j$.*

*Proof.* Since $(x^{\rho_i})^{s_k} = (x^{s_k})^{d-i}$, the matrix $\left[(x^{\rho_i})^{s_k}\right]_{i,k=1}^d$ is the Vandermonde matrix of $y_k = x^{s_k}$ with its rows in decreasing rather than increasing order, so $A_s(x^\rho) = \varepsilon \prod_{k<l} (x^{s_k} - x^{s_l})$ with a sign $\varepsilon = \pm 1$ depending only on $d$. Likewise $A_\rho(x^\rho) = \varepsilon \prod_{k<l} (x^{\rho_k} - x^{\rho_l})$, which is nonzero for $x \neq 1$ because the $\rho_k$ are distinct, and $\varepsilon$ cancels in the ratio.

We now take the limit $x \to 1$. Dividing each factor of numerator and denominator by $x - 1$ and using $\left(x^a - x^b\right)/(x - 1) \to a - b$, we get

$$\frac{A_s(x^\rho)}{A_\rho(x^\rho)} = \prod_{k<l} \frac{(x^{s_k} - x^{s_l})/(x-1)}{(x^{\rho_k} - x^{\rho_l})/(x-1)} \to \prod_{k<l} \frac{s_k - s_l}{\rho_k - \rho_l}. \tag{8}$$

Recall that $\rho_k = d - k$, so $\rho_k - \rho_l = l - k$, and that $s_k = \rho_k$ for $k \neq j$ and $s_j = \rho_j + \frac{1}{2}$. Every pair $(k, l)$ not containing $j$ therefore contributes the factor 1. The remaining $d - 1$ pairs are $(k, j)$ with $k < j$ and $(j, l)$ with $l > j$, so the limit equals

$$\begin{aligned}
&\prod_{k=1}^{j-1} \frac{s_k - s_j}{\rho_k - \rho_j} \prod_{l=j+1}^{d} \frac{s_j - s_l}{\rho_j - \rho_l} \\
&= \prod_{k=1}^{j-1} \frac{(\rho_k - \rho_j) - \frac{1}{2}}{\rho_k - \rho_j} \prod_{l=j+1}^{d} \frac{(\rho_j - \rho_l) + \frac{1}{2}}{\rho_j - \rho_l} \\
&= \prod_{k=1}^{j-1} \frac{(j-k) - \frac{1}{2}}{j-k} \prod_{l=j+1}^{d} \frac{(l-j) + \frac{1}{2}}{l-j}.
\end{aligned} \tag{9}$$

As $k$ runs over $1, ..., j-1$, $u = j - k$ runs over $1, ..., j-1$, and as $l$ runs over $j+1, ..., d$, $u = l - j$ runs over $1, ..., d-j$. Using $\prod_{u=1}^n (u + a) = \Gamma(n + a + 1)/\Gamma(a + 1)$ for $a = \pm\frac{1}{2}$ and $a = 0$, we obtain

$$
\begin{aligned}
\lim_{x \to 1} \frac{A_s(x^\rho)}{A_\rho(x^\rho)} &= \prod_{k<l} \frac{s_k - s_l}{\rho_k - \rho_l} \\
&= \prod_{u=1}^{j-1} \frac{u - \frac{1}{2}}{u} \prod_{u=1}^{d-j} \frac{u + \frac{1}{2}}{u} \\
&= \frac{\Gamma\left(j - \frac{1}{2}\right)}{\Gamma\left(\frac{1}{2}\right)\Gamma(j)} \cdot \frac{\Gamma\left(d - j + \frac{3}{2}\right)}{\Gamma\left(\frac{3}{2}\right)\Gamma(d - j + 1)} \\
&= c_j.
\end{aligned}
\tag{10}
$$

□

**Definition 1.7.** (Generalized power function and spherical function): *For positive-definite Hermitian $K$ and $\sigma \in \mathbb{C}^d$, let*

$$
p_\sigma(K) = (\det K)^{\sigma_d + \frac{d-1}{2}} \prod_{k=1}^{d-1} \Delta_k(K)^{\sigma_k - \sigma_{k+1} - 1}, \quad \varphi(K, \sigma) = \mathbb{E}_V[p_\sigma(V^* K V)], \tag{11}
$$

*with $V$ Haar distributed on $\mathrm{U}(d)$.*

These are the generalized power function and the spherical function of [22, Eqs. (2.45), (2.47)] (with $n = d$). There, $\Delta_k(y)$ is written as $\det \Pi_k K \Pi_k^*$ with the $k \times d$ matrix $\Pi_k = \left(I_k, 0_{k \times (d-k)}\right)$, which keeps the first $k$ rows and columns of $y$, and $p_\sigma(y)$ is denoted $p(y, \sigma + \varrho)$ with $\varrho_k = \frac{2k-d-1}{2}$.

**Lemma 1.8.** (The components are scaled spherical functions):
*Let $s = \rho + \frac{1}{2} e_j$ and $\sigma_k = s_k - \frac{d-1}{2}$. Then $\varphi_j(K) = \varphi(K, \sigma)$ for every positive-definite Hermitian $K$.*

*Proof.* By definition of $\sigma$, the exponents in $p_\sigma$ are $\sigma_k - \sigma_{k+1} - 1 = s_k - s_{k+1} - 1$ and $\sigma_d + \frac{d-1}{2} = s_d$. Since $s = \rho + \frac{1}{2} e_j$ and $\rho_k - \rho_{k+1} = 1$, the exponent $s_k - s_{k+1} - 1$ of $\Delta_k(y)$ for $k < d$ equals $\frac{1}{2}$ if $k = j$, $-\frac{1}{2}$ if $k = j - 1$, and $0$ otherwise. Since $\rho_d = 0$, the exponent $s_d$ of $\det y = \Delta_d(y)$ equals $\frac{1}{2}$ if $j = d$ and $0$ otherwise. Together, $\Delta_j$ carries the exponent $\frac{1}{2}$, $\Delta_{j-1}$ the exponent $-\frac{1}{2}$ (if $j \geq 2$), and all other minors the exponent $0$. Inserting these exponents into the definition of $p_\sigma$ gives, with $\Delta_0(y) = 1$,

$$
p_\sigma(K) = \Delta_j(K)^{\frac{1}{2}} \Delta_{j-1}(K)^{-\frac{1}{2}} = \left( \frac{\Delta_j(K)}{\Delta_{j-1}(K)} \right)^{\frac{1}{2}}. \tag{12}
$$

By (1.5), this equals $\delta_j(K)$, and since $\delta_j(K) > 0$, we get $p_\sigma(K) = \delta_j(K)$ for every positive-definite Hermitian $K$. With such $K$, for every unitary $V$, the matrix $y = V^* K V$ is again positive-definite Hermitian, so $p_\sigma(V^* K V) = \delta_j(V^* K V)$. Taking the expectation over $V$ and using the definitions of $\varphi(\cdot, \sigma)$ and $\varphi_j$ (Definition 1.4), we obtain

$$
\varphi(K, \sigma) = \mathbb{E}_V[p_\sigma(V^* K V)] = \mathbb{E}_V\left[\delta_j(V^* K V)\right] = \varphi_j(K). \tag{13}
$$

□

**Lemma 1.9.** (Explicit formula for the components): *For positive $\lambda$ with distinct entries, $\psi_j(\lambda) = A_{\rho + e_j/2}(\lambda) / A_\rho(\lambda)$.*

*Proof.* Let $s = \rho + \frac{1}{2} e_j$ and $\sigma_k = s_k - \frac{d-1}{2}$, so that $\varphi_j = \varphi(\cdot, \sigma)$ by Lemma 1.8. The entries of $\sigma$ are pairwise distinct, because the entries of $\rho$ are distinct integers and $s_j$ differs from $\rho_j$ by $\frac{1}{2}$. For $\lambda$ with distinct entries, the Gelfand–Naimark formula [22, Eq. (2.48)] states that

$$\varphi(K, \sigma) = \frac{\prod_{i=0}^{d-1} i!}{\prod_{i<k}(\sigma_k - \sigma_i)} \cdot \frac{\det\left[\lambda_i^{\sigma_k + \frac{d-1}{2}}\right]_{i,k}}{\prod_{i<k}(\lambda_k - \lambda_i)}, \tag{14}$$

where $\lambda_1, ..., \lambda_d$ are the eigenvalues of $K$. Since $\sigma_k + \frac{d-1}{2} = s_k$ and $\prod_{i<k}(\lambda_k - \lambda_i) = \varepsilon A_\rho(\lambda)$ with a sign $\varepsilon = \pm 1$ depending only on $d$, we obtain, at all $\lambda$ with distinct entries,

$$\varphi_j(K) = \varphi(K, \sigma) = \frac{\prod_{i=0}^{d-1} i!}{\prod_{i<k}(\sigma_k - \sigma_i)} \cdot \frac{\det\left[\lambda_i^{s_k}\right]_{i,k=1,...,d}}{\varepsilon A_\rho(\lambda)} = \kappa_j \frac{A_s(\lambda)}{A_\rho(\lambda)}, \quad \kappa_j = \frac{\prod_{i=0}^{d-1} i!}{\varepsilon \prod_{i<k}(\sigma_k - \sigma_i)}, \tag{15}$$

where $\kappa_j$ does not depend on $\lambda$ and the $\varepsilon$ is due to $A_\rho(\lambda)$ changing the order of columns compared to the standard definition of the Vandermonde matrix.

To determine $\kappa_j$, note that $x^\rho$ has distinct entries for $x \neq 1$, so $\varphi_j(x^\rho) = \kappa_j A_s(x^\rho)/A_\rho(x^\rho)$, which tends to $\kappa_j c_j$ as $x \to 1$ by Lemma 1.6. On the other hand, $\varphi_j$ is continuous with $\varphi_j(1, ..., 1) = 1$ by Lemma 1.5, so $\varphi_j(x^\rho) \to 1$. Hence $c_j = 1/\kappa_j$, and $\psi_j = c_j \varphi_j = A_s/A_\rho$. $\square$

Although each $\psi_j$ is defined as an average over random rotations, Lemma 1.9 expresses it as a ratio of two determinants. This algebraic form is what allows us to sum the components in the next lemma.

**Lemma 1.10.** (Decomposition of the square-root trace): *For all positive $\lambda$,*

$$\sum_{i=1}^{d} \sqrt{\lambda_i} = \sum_{j=1}^{d} \psi_j(\lambda). \tag{1.17}$$

*In particular, $\sum_{j=1}^{d} c_j = d$.*

*Proof.* By the Leibniz formula, $A_s(\lambda) = \sum_\sigma \omega_\sigma^s(\lambda), \quad \omega_\sigma^s(\lambda) = \operatorname{sgn}(\sigma) \prod_{k=1}^{d} \lambda_{\sigma(k)}^{s_k}$, summing over all permutations $\sigma$ of $\{1, ..., d\}$. Fix $\sigma$. In $\omega_\sigma^\rho$, the variable $\lambda_{\sigma(j)}$ carries the exponent $\rho_j$, so multiplying by $\sqrt{\lambda_{\sigma(j)}}$ raises this exponent by $\frac{1}{2}$ and leaves all others unchanged:

$$\omega_\sigma^\rho(\lambda) \sqrt{\lambda_{\sigma(j)}} = \omega_\sigma^{\rho + e_j/2}(\lambda). \tag{18}$$

Since $\sum_j \sqrt{\lambda_{\sigma(j)}} = \sum_i \sqrt{\lambda_i}$ for every $\sigma$, we obtain

$$\begin{aligned}
\left(\sum_i \sqrt{\lambda_i}\right) A_\rho(\lambda) &= \sum_\sigma \left(\sum_{j=1}^{d} \sqrt{\lambda_{\sigma(j)}}\right) \omega_\sigma^\rho(\lambda) \\
&= \sum_\sigma \sum_{j=1}^{d} \omega_\sigma^{\rho + e_j/2}(\lambda) \\
&= \sum_{j=1}^{d} \sum_\sigma \omega_\sigma^{\rho + e_j/2}(\lambda) = \sum_{j=1}^{d} A_{\rho + e_j/2}(\lambda).
\end{aligned} \tag{19}$$

For distinct $\lambda_i$, dividing by $A_\rho(\lambda) \neq 0$ and applying Lemma 1.9 gives the claim. For general positive $\lambda$, the vectors $\lambda^{(n)}$ with $\lambda_i^{(n)} = \lambda_i + i/n$ have distinct entries and converge to $\lambda$. Both sides of the claim are continuous by Lemma 1.5, so the claim holds at $\lambda$. Finally, we evaluate (1.17) at $\lambda = (1, ..., 1)$. The left side is $\sum_{i=1}^{d} \sqrt{1} = d$, and since $\varphi_j(1, ..., 1) = 1$ by Lemma 1.5, the right side is $\sum_{j=1}^{d} c_j \varphi_j(1, ..., 1) = \sum_{j=1}^{d} c_j$. Hence $\sum_{j=1}^{d} c_j = d$. $\square$

***Remark* 1.11.** (The case $d = 2$): For $d = 2$ we have $\rho = (1, 0)$, so $s = \left(\frac{3}{2}, 0\right)$ for $j = 1$ and $s = \left(1, \frac{1}{2}\right)$ for $j = 2$. For $\lambda = (a, b)$ with $a \neq b$,

$$
\begin{aligned}
A_{\rho}(\lambda) &= \det\begin{pmatrix} a & 1 \\ b & 1 \end{pmatrix} = a - b \\
A_{\left(\frac{3}{2}, 0\right)}(\lambda) &= \det\begin{pmatrix} a^{3/2} & 1 \\ b^{3/2} & 1 \end{pmatrix} = a^{3/2} - b^{3/2} \\
A_{\left(1, \frac{1}{2}\right)}(\lambda) &= \det\begin{pmatrix} a & \sqrt{a} \\ b & \sqrt{b} \end{pmatrix} = \sqrt{ab}\left(\sqrt{a} - \sqrt{b}\right).
\end{aligned}
\tag{20}
$$

Using $a - b = \left(\sqrt{a} - \sqrt{b}\right)\left(\sqrt{a} + \sqrt{b}\right)$ and $a^{3/2} - b^{3/2} = \left(\sqrt{a} - \sqrt{b}\right)\left(a + \sqrt{ab} + b\right)$, Lemma 1.9 gives

$$
\psi_1 = \frac{a^{3/2} - b^{3/2}}{a - b} = \frac{a + \sqrt{ab} + b}{\sqrt{a} + \sqrt{b}}, \quad \psi_2 = \frac{\sqrt{ab}\left(\sqrt{a} - \sqrt{b}\right)}{a - b} = \frac{\sqrt{ab}}{\sqrt{a} + \sqrt{b}}. \tag{21}
$$

Indeed $\psi_1 + \psi_2 = \left(\sqrt{a} + \sqrt{b}\right)^2 / \left(\sqrt{a} + \sqrt{b}\right) = \sqrt{a} + \sqrt{b}$, as stated in Lemma 1.10. From (4.4), $c_1 = \Gamma(5/2)/\Gamma(3/2) = \frac{3}{2}$ and $c_2 = \Gamma(3/2)/\Gamma(1/2) = \frac{1}{2}$.

So far, we have reduced the data to complex Wishart matrices (Lemma 1.3), defined components as averages of Cholesky diagonals over random rotations (Definition 1.4), and shown that they sum to the square-root trace (Lemma 1.10). It remains to show how sampling affects these components. By Lemma 1.3, a sample covariance with population covariance $C$ has the form $C^{1/2}WC^{1/2}$. We show that $\mathbb{E}\left[\varphi_j\left(C^{1/2}WC^{1/2}\right)\right] = \gamma_{r,j}\varphi_j(C)$, where $\gamma_{r,j}$ depends only on $j$ and the number of complex observations $r$, not on $C$ (Lemma 1.12). This is the matrix analogue of $\mathbb{E}[s] = \gamma_r\sigma$.

**Lemma 1.12.** (Sample covariances rescale the components): *Let $C \in \mathbb{C}^{d \times d}$ be a fixed positive-definite Hermitian matrix and $W = \frac{1}{r}GG^*$, where $G \in \mathbb{C}^{d \times r}$ has independent standard complex Gaussian entries and $r \geq d$. Then*

$$
\mathbb{E}\left[\varphi_j\left(C^{1/2}WC^{1/2}\right)\right] = \gamma_{r,j}\varphi_j(C), \tag{1.23}
$$

*with $\gamma_{r,j}$ as in Equation (4.4). The same holds with $\psi_j$ in place of $\varphi_j$.*

*Proof.* Let $M = C^{1/2}WC^{1/2}$ and let $V$ be Haar distributed and independent of $W$. Write $\mathbb{E}_V$ and $\mathbb{E}_W$ for the averages over $V$ and $W$. The map $(V, W) \mapsto \delta_j(V^*MV)$ is continuous (hence measurable) and nonnegative, and $V$ and $W$ are independent. By Tonelli's theorem, we may therefore swap the order of the averages:

$$
\mathbb{E}_W\left[\varphi_j(M)\right] = \mathbb{E}_W\mathbb{E}_V\left[\delta_j(V^*MV)\right] = \mathbb{E}_V\mathbb{E}_W\left[\delta_j(V^*MV)\right]. \tag{24}
$$

We now compute the inner average $\mathbb{E}_W$ for fixed $V$.

We first separate $C$ from $W$. Fix $V$ and let $B = V^*C^{1/2}$. The QR decomposition of $B^*$ gives $B = TO$ with $T$ lower triangular with positive diagonal and $O$ unitary. Then $TT^* = BB^* = V^*CV$, so $T$ is the Cholesky factor of $V^*CV$ and $T_{jj} = \delta_j(V^*CV)$. Moreover, since $C^{1/2}$ is Hermitian, $B^* = C^{1/2}V$, and hence

$$
V^*MV = V^*C^{1/2}WC^{1/2}V = BWB^* = (TO)W(TO)^* = T(OWO^*)T^*. \tag{25}
$$

Let $OWO^* = \Lambda\Lambda^*$ be the Cholesky factorization. Then

$$V^*MV = T\Lambda\Lambda^*T^* = (T\Lambda)(T\Lambda)^*. \tag{26}$$

The factor $T\Lambda$ is a product of two lower triangular matrices, hence lower triangular. Its diagonal entries are $(T\Lambda)_{jj} = T_{jj}\Lambda_{jj} > 0$. By uniqueness of the Cholesky factorization, $T\Lambda$ is therefore the Cholesky factor of $V^*MV$. Since $\delta_j$ reads off the diagonal of the Cholesky factor (not of the matrix itself), we obtain

$$\delta_j(V^*MV) = T_{jj}\Lambda_{jj} = \delta_j(V^*CV) \cdot \delta_j(OWO^*). \tag{27}$$

The matrices $T$ and $O$ are determined by $V$ and $C$ alone, so they are deterministic with respect to $W$. In particular, $\delta_j(V^*CV) = T_{jj}$ is a constant that can be pulled out of $\mathbb{E}_W$:

$$\mathbb{E}_W\left[\delta_j(V^*MV)\right] = \delta_j(V^*CV) \cdot \mathbb{E}_W\left[\delta_j(OWO^*)\right]. \tag{28}$$

Since $O$ is a fixed unitary matrix, $OWO^*$ has the same distribution as $W$ by Lemma 1.3, so $\mathbb{E}_W\left[\delta_j(OWO^*)\right] = \mathbb{E}_W\left[\delta_j(W)\right]$. Hence

$$\mathbb{E}_W\left[\delta_j(V^*MV)\right] = \delta_j(V^*CV) \cdot \mathbb{E}_W\left[\delta_j(W)\right]. \tag{29}$$

Averaging over $V$ gives $\mathbb{E}_W\left[\varphi_j(M)\right] = \varphi_j(C)\mathbb{E}_W\left[\delta_j(W)\right]$. It remains to compute $\mathbb{E}\left[\delta_j(W)\right]$. We have $\delta_j(W) = r^{-1/2}\delta_j(GG^*)$. Let $g_1, ..., g_d \in \mathbb{C}^r$ be the rows of $G$, and write $\langle u, v \rangle = \sum_{m=1}^r u_m \overline{v_m}$. Then $(GG^*)_{ab} = \langle g_a, g_b \rangle$, so the leading $k \times k$ block of $GG^*$ is the matrix $[\langle g_a, g_b \rangle]_{a,b=1}^k$, the Gram matrix of $g_1, ..., g_k$. By Equation (1.5), $\delta_j(GG^*)^2$ is therefore a ratio of Gram determinants:

$$\delta_j(GG^*)^2 = \frac{\det[\langle g_a, g_b \rangle]_{a,b=1}^{j}}{\det[\langle g_a, g_b \rangle]_{a,b=1}^{j-1}}. \tag{30}$$

A Gram determinant is the squared volume of the parallelotope spanned by the vectors, and the volume spanned by $g_1, ..., g_j$ equals the volume spanned by $g_1, ..., g_{j-1}$ times the distance from $g_j$ to their span. Hence $\delta_j(GG^*)^2$ is the squared distance from $g_j$ to the span of $g_1, ..., g_{j-1}$. Let $\mathcal{S} = \operatorname{span}(g_1, ..., g_{j-1})$. The distance from $g_j$ to $\mathcal{S}$ is the norm of the component of $g_j$ orthogonal to $\mathcal{S}$, so $\operatorname{dist}_j^2 = \left\|P_{\mathcal{S}^\perp} g_j\right\|^2$, where $P_{\mathcal{S}^\perp}$ is the orthogonal projection onto $\mathcal{S}^\perp$. Since $g_1, ..., g_{j-1}$ are linearly independent almost surely (Lemma 1.3), $\dim \mathcal{S}^\perp = r - j + 1$. We condition on $g_1, ..., g_{j-1}$, which fixes $\mathcal{S}$. Since $g_j$ is independent of $g_1, ..., g_{j-1}$, it remains a vector with independent standard complex Gaussian entries. Choose a unitary $F$, depending only on $g_1, ..., g_{j-1}$, that maps $\mathcal{S}^\perp$ onto the span of the first $r - j + 1$ standard basis vectors. Write $g_j = s + t$ with $s \in \mathcal{S}$ and $t \in \mathcal{S}^\perp$, so that $P_{\mathcal{S}^\perp} g_j = t$ and $\operatorname{dist}_j^2 = \|t\|^2$. Let $E = \operatorname{span}(e_1, ..., e_{r-j+1})$, so that $F(\mathcal{S}^\perp) = E$.

- Since $t \in \mathcal{S}^\perp$, we have $Ft \in E$, i.e. the last $j - 1$ coordinates of $Ft$ vanish.
- Every $e \in E$ is of the form $e = Ft'$ with $t' \in \mathcal{S}^\perp$. Since $F$ is unitary, $\langle Fs, e \rangle = \langle Fs, Ft' \rangle = \langle s, t' \rangle = 0$, so $Fs \perp E$, i.e. the first $r - j + 1$ coordinates of $Fs$ vanish.

Hence $(Fg_j)_l = (Ft)_l + (Fs)_l = (Ft)_l$ for $l \leq r - j + 1$. Using that $F$ preserves norms, we obtain

$$\operatorname{dist}_j^2 = \|t\|^2 = \|Ft\|^2 = \sum_{l=1}^{r-j+1} |(Ft)_l|^2 = \sum_{l=1}^{r-j+1} \left|(Fg_j)_l\right|^2. \tag{31}$$

After conditioning, $F$ is fixed[3], so by unitary invariance (see the proof of Lemma 1.3) $Fg_j$ has the same distribution as $g_j$. Thus $\mathrm{dist}_j^2$ is a sum of $r - j + 1$ independent terms $|z|^2 = X^2 + Y^2$ with $X, Y \overset{\text{iid}}{\sim} \mathcal{N}\left(0, \frac{1}{2}\right)$, each $\mathrm{Exp}(1)$ distributed. Hence $\delta_j(GG^*)^2 \sim \mathrm{Gamma}(r - j + 1, 1)$. Since $\mathbb{E}\,\sqrt{\xi} = \Gamma\left(m + \frac{1}{2}\right)/\Gamma(m)$ for $\xi \sim \mathrm{Gamma}(m, 1)$,

$$\mathbb{E}_W\left[\delta_j(W)\right] = \frac{1}{\sqrt{r}} \frac{\Gamma\left(r - j + \frac{3}{2}\right)}{\Gamma(r - j + 1)} = \gamma_{r,j}. \tag{32}$$

□

Our estimator involves two sample covariances, so the rescaling occurs twice.

**Lemma 1.13.** (Expected components of $H$): $\mathbb{E}\left[\varphi_j(H)\right] = \gamma_{p,j}\gamma_{q,j}\varphi_j\left(\Sigma_1^{1/2}\Sigma_2\Sigma_1^{1/2}\right)$.

*Proof.* Let $C := \Sigma_1^{1/2}\Sigma_2\Sigma_1^{1/2}$. Since $\varphi_j$ depends only on eigenvalues, we may replace any Hermitian matrix by another with the same eigenvalues. Write $K_1 \sim K_2$ if $K_1$ and $K_2$ have the same eigenvalues. Let $F = \Sigma_1^{1/2}\Sigma_2^{1/2}$ and $B = \Sigma_1^{1/2}S_2\Sigma_1^{1/2} = FW_2F^*$ (Lemma 1.3). Since $F$ is invertible and $W_2$ is positive definite (Lemma 1.3), $B$ is positive definite: for $x \neq 0$, $x^*Bx = (F^*x)^*W_2(F^*x) > 0$. Since $A_1A_2 \sim A_2A_1$ for square matrices $A_1, A_2$, we obtain

$$\begin{aligned}
H &= L^*(S_1L) \sim (S_1L)L^* = S_1S_2, \\
S_1S_2 &= \Sigma_1^{1/2}\left(W_1\Sigma_1^{1/2}S_2\right) \sim W_1\Sigma_1^{1/2}S_2\Sigma_1^{1/2} = W_1B, \\
W_1B &= \left(W_1B^{1/2}\right)B^{1/2} \sim B^{1/2}W_1B^{1/2}.
\end{aligned} \tag{33}$$

By the chain above and Lemma 1.5, $\varphi_j(H) = \varphi_j\left(B^{1/2}W_1B^{1/2}\right)$. Then $B$ is a fixed positive-definite matrix, and $W_1 = \frac{1}{p}G_1G_1^*$ is independent of $W_2$, with $G_1$ as in Lemma 1.3. This is the setting of Lemma 1.12 with $C = B$, $W = W_1$ and $r = p$, which gives

$$\mathbb{E}_{W_1}\left[\varphi_j(H)\right] = \mathbb{E}_{W_1}\left[\varphi_j\left(B^{1/2}W_1B^{1/2}\right)\right] = \gamma_{p,j}\varphi_j(B). \tag{34}$$

Averaging over $W_2$ (Tonelli's theorem, as $\varphi_j \geq 0$) yields $\mathbb{E}\left[\varphi_j(H)\right] = \gamma_{p,j}\mathbb{E}_{W_2}\left[\varphi_j(B)\right]$.

Next, $B = FW_2F^*$ has the same eigenvalues as $W_2F^*F$, hence as $(F^*F)^{1/2}W_2(F^*F)^{1/2}$. Lemma 1.12 with $r = q$ gives $\mathbb{E}\left[\varphi_j(B)\right] = \gamma_{q,j}\varphi_j(F^*F)$. Finally, $F^*F = \Sigma_2^{1/2}\Sigma_1\Sigma_2^{1/2}$ has the same eigenvalues as $\Sigma_1\Sigma_2$, hence as $C$. □

We can now prove the main result.

*Proof of Proposition 1.1.* We first show unbiasedness. Write $H = W\,\mathrm{diag}(\lambda)W^*$ with $W$ unitary. Since $\ell_j = \delta_j(U^*\,\mathrm{diag}(\lambda)U)$ with $U$ Haar distributed and independent of the data, and $\varphi_j$ is invariant under unitary conjugation,

$$\mathbb{E}_U\left[\ell_j\right] = \varphi_j(\mathrm{diag}(\lambda)) = \varphi_j(H) \tag{35}$$

. By Lemma 1.10, $\mathrm{tr}\left(H^{1/2}\right) = \sum_j c_j\varphi_j(H)$. Substituting both into Definition 4.7, we get:

$$\mathbb{E}_U\left[\hat{T}\right] = \sum_{j=1}^{d} c_j\varphi_j(H) + \sum_{j=1}^{d} c_j\left(a_j - 1\right)\varphi_j(H) = \sum_{j=1}^{d} c_ja_j\varphi_j(H). \tag{36}$$

By Lemma 1.13 and $a_j\gamma_{p,j}\gamma_{q,j} = 1$,

[3] $F$ is determined by $\mathcal{S} = \mathrm{span}\left(g_1, ..., g_{j-1}\right)$, hence by $g_1, ..., g_{j-1}$ alone. Conditioning on these rows therefore makes $F$ a deterministic unitary matrix, while $g_j$, being independent of them, keeps its distribution.

$$
\begin{aligned}
\mathbb{E}\big[\hat{T}\big] &= \sum_{j=1}^{d} c_j \varphi_j\left(\Sigma_1^{1/2}\Sigma_2\Sigma_1^{1/2}\right) = \sum_{j=1}^{d} \psi_j\left(\Sigma_1^{1/2}\Sigma_2\Sigma_1^{1/2}\right) \\
&= \mathrm{tr}\left(\sqrt{\Sigma_1^{1/2}\Sigma_2\Sigma_1^{1/2}}\right) = T(\Sigma_1, \Sigma_2),
\end{aligned}
\tag{37}
$$

where the third equality is Lemma 1.10.

The expectations above exist because $\hat{T} \in L^2$, shown in Section A.2. This concludes the proof for unbiasedness. We will now prove finite variance. □

## A.2 Variance bound for $\hat{T}$

Throughout, $p, q \geq d$ and $\nu = 1/p + 1/q$. We write $\hat{T} = \mathrm{tr}\big(H^{1/2}\big) + \Xi$ with $\Xi = \sum_j c_j\big(a_j - 1\big)\ell_j$, and set $\beta = \sum_j c_j\big(a_j - 1\big)$.

**Lemma 1.14.** (Gamma ratios): *For integers $k, j \geq 1$:*

$$
\sqrt{k - \frac{1}{4}} \leq \frac{\Gamma\left(k + \frac{1}{2}\right)}{\Gamma(k)} \leq \sqrt{k}, \quad \frac{\Gamma\left(j - \frac{1}{2}\right)}{\Gamma(j)} \leq \frac{1}{\sqrt{j - \frac{3}{4}}}. \tag{38}
$$

*Proof.* Upper bound: $\Gamma$ is log-convex, i.e. $\Gamma(tx + (1-t)y) \leq \Gamma(x)^t \Gamma(y)^{1-t}$. With $x = k$, $y = k + 1$, $t = 1/2$ we have $tx + (1-t)y = k + 1/2$, hence

$$
\Gamma(k + 1/2) \leq \Gamma(k)^{1/2}\Gamma(k+1)^{1/2} = \Gamma(k)^{1/2}(k\Gamma(k))^{1/2} = \sqrt{k}\Gamma(k). \tag{39}
$$

Lower bound: Watson's inequality [23] says

$$
\Gamma(x+1)/\Gamma(x+1/2) > \sqrt{x + 1/4} \tag{40}
$$

for $x > -1/4$. Inserting $x = k - 1/2$ gives

$$
\Gamma(k+1/2)/\Gamma(k) > \sqrt{(k - 1/2) + 1/4} = \sqrt{k - 1/4}. \tag{41}
$$

Third bound: inserting $x = j - 1$ gives $\Gamma(j)/\Gamma(j - 1/2) > \sqrt{(j-1) + 1/4} = \sqrt{j - 3/4}$, and taking reciprocals gives $\Gamma(j - 1/2)/\Gamma(j) < 1/\sqrt{j - 3/4}$. □

**Lemma 1.15.** (Coefficients): *For $j = 1, ..., d$:*

*(i)* $c_j \leq (2/\pi)\sqrt{(d - j + 1)/(j - 3/4)}$*;*

*(ii)* $a_j \geq 1$ *and* $a_j - 1 \leq \frac{1}{2}\sum_{r \in \{p,q\}} (j - 3/4)/(r - j + 3/4)$*;*

*(iii)* $\beta \leq \big(d^2/2 + d^{3/2}\big)\nu$*.*

*Proof.* (i) By Definition 4.5, $c_j = \frac{1}{\Gamma(1/2)\Gamma(3/2)} \cdot \Gamma(j - 1/2)/\Gamma(j) \cdot \Gamma(d - j + 3/2)/\Gamma(d - j + 1)$, and $\Gamma(1/2)\Gamma(3/2) = \sqrt{\pi} \cdot \sqrt{\pi}/2 = \pi/2$. For the first ratio, the third bound of Lemma 1.14 gives $\Gamma(j - 1/2)/\Gamma(j) \leq 1/\sqrt{j - 3/4}$. For the second ratio, the upper bound of Lemma 1.14 with $k = d - j + 1$ gives $\Gamma(d - j + 3/2)/\Gamma(d - j + 1) = \Gamma(k + 1/2)/\Gamma(k) \leq \sqrt{k} = \sqrt{d - j + 1}$. Multiplying,

$$
c_j \leq \frac{2}{\pi} \cdot \frac{1}{\sqrt{j - 3/4}} \cdot \sqrt{d - j + 1} = (2/\pi)\sqrt{(d - j + 1)/(j - 3/4)}. \tag{42}
$$

(ii) Let $k = r - j + 1$, so that $k \leq r$ because $j \geq 1$. By Definition 4.5, $\gamma_{r,j} = r^{-1/2}\Gamma(k + 1/2)/\Gamma(k)$. Squaring the first two bounds of Lemma 1.14 gives

$$
k - 1/4 \leq (\Gamma(k + 1/2)/\Gamma(k))^2 \leq k. \tag{43}
$$

Since $\gamma_{r,j}^2 = (1/r)(\Gamma(k+1/2)/\Gamma(k))^2$, multiplying by $1/r$ gives

$$(k - 1/4)/r \leq \gamma_{r,j}^2 \leq k/r. \tag{44}$$

Now $k - 1/4 = r - j + 3/4$ and $k \leq r$, so

$$(r - j + 3/4)/r \leq \gamma_{r,j}^2 \leq 1. \tag{45}$$

Hence $\gamma_{r,j} \leq 1$ for both $r \in \{p, q\}$, so $a_j = 1/\left(\gamma_{p,j}\gamma_{q,j}\right) \geq 1$. With $u_r = (j - 3/4)/r$, which lies in $(0, 1)$ since $r \geq d \geq j \geq 1$, the lower bound reads $\gamma_{r,j}^2 \geq 1 - u_r$. Therefore $1/\gamma_{r,j} \leq (1 - u_r)^{-1/2}$ for $r \in \{p, q\}$, and so

$$a_j = \frac{1}{\gamma_{p,j}\gamma_{q,j}} \leq \left(1 - u_p\right)^{-1/2}\left(1 - u_q\right)^{-1/2}. \tag{46}$$

Apply $xy \leq (x^2 + y^2)/2$ with $x = \left(1 - u_p\right)^{-1/2}$ and $y = \left(1 - u_q\right)^{-1/2}$:

$$a_j \leq \frac{1}{2}\left(\left(1 - u_p\right)^{-1} + \left(1 - u_q\right)^{-1}\right). \tag{47}$$

$$a_j - 1 \leq \frac{1}{2} \sum_{r \in \{p,q\}} \left((1 - u_r)^{-1} - 1\right). \tag{48}$$

Finally $1 - u_r = (r - j + 3/4)/r$, so

$$(1 - u_r)^{-1} - 1 = u_r/(1 - u_r) = \frac{(j - 3/4)/r}{(r - j + 3/4)/r} = (j - 3/4)/(r - j + 3/4), \tag{49}$$

which is the claim.

(iii) By (ii) and $c_j \geq 0$, $\beta = \sum_j c_j\left(a_j - 1\right) \leq \frac{1}{2}\left(\Theta_p + \Theta_q\right)$ with, for $r \in \{p, q\}$,

$$\Theta_r := \sum_j c_j(j - 3/4)/(r - j + 3/4) \leq \frac{2}{\pi} \sum_j \sqrt{(d - j + 1)(j - 3/4)}/(r - j + 3/4). \tag{50}$$

Since $r \geq d$ and $j - 3/4 > 0$, we have $(j - 3/4)/r \leq (j - 3/4)/d$, hence

$$(r - j + 3/4)/r = 1 - (j - 3/4)/r \geq 1 - (j - 3/4)/d = (d - j + 3/4)/d. \tag{51}$$

Taking reciprocals, $1/(r - j + 3/4) \leq (d/r)/(d - j + 3/4)$. Insert this into the bound for $\Theta_r$:

$$\Theta_r \leq \frac{2}{\pi} \frac{d}{r} \sum_{j=1}^{d} \sqrt{(d - j + 1)(j - 3/4)}/(d - j + 3/4). \tag{52}$$

Substitute $i = d - j + 1$, which runs through $1, ..., d$ as $j$ does, and put $D = d + 1/4$. Then $d - j + 1 = i, \quad j - 3/4 = d - i + 1/4 = D - i, \quad d - j + 3/4 = i - 1/4$, so

$$\Theta_r \leq \frac{2}{\pi} \frac{d}{r} \sum_{i=1}^{d} g(i), \quad g(t) := \sqrt{t(D - t)}/(t - 1/4). \tag{53}$$

To separate the dominant part of $g$, write $\sqrt{t(D - t)} = \sqrt{(D - t)/t} \cdot t$ and $t = (t - 1/4) + 1/4$:

$$
\begin{aligned}
g(t) &= \sqrt{\frac{D-t}{t}} \cdot \frac{t}{t-\frac{1}{4}} \\
&= \sqrt{\frac{D-t}{t}} \cdot \frac{\left(t-\frac{1}{4}\right)+\frac{1}{4}}{t-\frac{1}{4}} \\
&= \sqrt{\frac{D-t}{t}} \left(1+\frac{\frac{1}{4}}{t-\frac{1}{4}}\right) \\
&= \underbrace{\sqrt{\frac{D-t}{t}}}_{\text{first part}} + \underbrace{\sqrt{\frac{D-t}{t}} \cdot \frac{\frac{1}{4}}{t-\frac{1}{4}}}_{\text{second part}}.
\end{aligned}
\tag{54}
$$

The function $g$ is decreasing on $[1, D)$, as a product of two positive decreasing factors. Hence $g(i) \leq \int_{i-1}^{i} g(t)\,\mathrm{d}t$ for $i \geq 2$, and summing over $i = 2, ..., d$,

$$
\sum_{i=1}^{d} g(i) \leq g(1) + \int_{1}^{d} g(t)\,\mathrm{d}t. \tag{55}
$$

Here $g(1) = \sqrt{D-1}/(1-1/4) = \frac{4}{3}\sqrt{d-3/4} \leq \frac{4}{3}\sqrt{d}$, and for the first part of $g$

$$
\int_{1}^{d} \sqrt{(D-t)/t}\,\mathrm{d}t \leq \int_{0}^{D} \sqrt{(D-t)/t}\,\mathrm{d}t = \pi D/2. \tag{56}
$$

For the second part of $g$, the term $(1/4)\sqrt{(D-t)/t}/(t-1/4)$, we use $\sqrt{D-t} \leq \sqrt{D}$ and $t - 1/4 \geq 3t/4$ (for $t \geq 1$):

$$
\begin{aligned}
\int_{1}^{d} \left(\frac{1}{4}\right) \frac{\sqrt{\frac{D-t}{t}}}{t-\frac{1}{4}}\,\mathrm{d}t &= \int_{1}^{d} \left(\frac{1}{4}\right) \frac{\sqrt{D-t}}{\sqrt{t}} \cdot \frac{4}{4t-1}\,\mathrm{d}t \\
&\leq \int_{1}^{d} \left(\frac{1}{4}\right) \frac{\sqrt{D}}{\sqrt{t}} \cdot \frac{4}{4t-1}\,\mathrm{d}t \quad (\text{since } \sqrt{D-t} < \sqrt{D}) \\
&\leq \int_{1}^{d} \left(\frac{1}{4}\right) \frac{\sqrt{D}}{\sqrt{t}} \cdot \frac{4}{3t}\,\mathrm{d}t \quad (\text{since } 4t-1 > 3t \text{ for } t > 1) \\
&= \frac{\sqrt{D}}{3} \int_{1}^{d} t^{-\frac{3}{2}}\,\mathrm{d}t \\
&\leq \frac{\sqrt{D}}{3} \int_{1}^{\infty} t^{-\frac{3}{2}}\,\mathrm{d}t \\
&= \frac{\sqrt{D}}{3} \left[-2t^{-\frac{1}{2}}\right]_{1}^{\infty} = \frac{2}{3}\sqrt{D}.
\end{aligned}
\tag{57}
$$

Collecting the three bounds,

$$
\begin{aligned}
\sum_{i=1}^{d} g(i) &\leq \frac{4}{3}\sqrt{d} + \frac{\pi}{2}D + \frac{2}{3}\sqrt{D} \\
&= \frac{4}{3}\sqrt{d} + \frac{\pi}{2}d + \frac{\pi}{8} + \frac{2}{3}\sqrt{d + \frac{1}{4}} \\
&\leq \frac{\pi}{2}d + \left(\frac{4}{3} + 0.4 + \frac{2}{3} \cdot 1.12\right)\sqrt{d},
\end{aligned}
\tag{58}
$$

where we used $d \geq 1$, $D = d + 1/4 \leq 5d/4$, hence $\sqrt{D} \leq \sqrt{5/4}\sqrt{d} \leq 1.12\sqrt{d}$, and $\pi/8 \leq 0.4 \leq 0.4\sqrt{d}$. The coefficient of $\sqrt{d}$ is therefore at most

$$
\frac{4}{3} + \frac{2}{3} \cdot 1.12 + 0.4 = 1.3333 + 0.7467 + 0.4 = 2.48,
\tag{59}
$$

that is,

$$
\sum_{i=1}^{d} g(i) \leq \frac{\pi}{2}d + 2.48\sqrt{d}.
\tag{60}
$$

Now we return to $\beta$. At the start of this proof we showed $\beta \leq \frac{1}{2}\left(\Theta_p + \Theta_q\right)$, and above we showed $\Theta_r \leq \frac{2}{\pi}\frac{d}{r}\sum_{i=1}^{d} g(i)$ for $r \in \{p, q\}$. Hence for $r \in \{p, q\}$,

$$
\begin{aligned}
\beta \leq \frac{1}{2}\left(\Theta_p + \Theta_q\right) &\leq \frac{1}{2} \cdot \frac{2}{\pi}\left(\frac{d}{p} + \frac{d}{q}\right)\sum_{i=1}^{d} g(i) \\
&= \frac{d\nu}{\pi}\sum_{i=1}^{d} g(i),
\end{aligned}
\tag{61}
$$

where we used $d/p + d/q = d\nu$. Inserting the bound on $\sum_i g(i)$,

$$
\begin{aligned}
\beta \leq \frac{d\nu}{\pi}\left(\frac{\pi}{2}d + 2.48\sqrt{d}\right) &= \frac{d^2}{2}\nu + \frac{2.48}{\pi}d^{\frac{3}{2}}\nu \\
&\leq \left(\frac{d^2}{2} + d^{\frac{3}{2}}\right)\nu,
\end{aligned}
\tag{62}
$$

because $2.48/\pi = 0.789... < 1$. $\square$

**Lemma 1.16.** (Variance of the main term): $\operatorname{Var}\left(\operatorname{tr}\left(H^{1/2}\right)\right) \leq \frac{1}{2}\operatorname{tr}(\Sigma_1\Sigma_2)\nu$.

*Proof.* Since $\operatorname{tr}\left(H^{1/2}\right)$ depends only on the eigenvalues of $H$, we may take $L = S_2^{1/2}$, so

$$
H = S_2^{1/2}S_1S_2^{1/2} = \frac{1}{p}S_2^{1/2}\Sigma_1^{1/2}G_1G_1^*\Sigma_1^{1/2}S_2^{1/2}.
\tag{63}
$$

By Lemma 1.3, $S_1 = \Sigma_1^{1/2}G_1G_1^*\Sigma_1^{1/2}/p$ with $G_1$ a $d \times p$ matrix of independent standard complex Gaussian entries. Write $f = \operatorname{tr}\left(H^{1/2}\right)$.

**Splitting the variance.** By the Efron–Stein inequality for the independent blocks $G_1, G_2$ ([24], Thm. 3.1), $\operatorname{Var}(f) \leq \mathbb{E}[\operatorname{Var}(f \mid G_2)] + \mathbb{E}[\operatorname{Var}(f \mid G_1)]$. We bound the first term. The second follows by exchanging the roles of the two samples.

**Smoothing.** Fix $G_2$, so that $S_2$ is fixed and $f$ is a function of $G_1$ alone. For $\varepsilon > 0$ let $H_\varepsilon = H + \varepsilon I$ and $f_\varepsilon = \operatorname{tr}\left(H_\varepsilon^{1/2}\right)$. Since $H_\varepsilon \succeq \varepsilon I$ is invertible and $Y \mapsto Y^{1/2}$ is smooth on such matrices, $f_\varepsilon$ is $C^1$ in $G_1$.

**Computing the gradient.** Differentiating $Y^2 = H_\varepsilon$ gives $\mathrm{d}H_\varepsilon = \mathrm{d}Y \cdot Y + Y \cdot \mathrm{d}Y$ for $Y = H_\varepsilon^{1/2}$, hence $\operatorname{tr}(Y^{-1}\,\mathrm{d}H_\varepsilon) = 2\operatorname{tr}(\mathrm{d}Y)$, i.e.

$$
\begin{aligned}
\mathrm{d}f_\varepsilon &= \mathrm{d}\operatorname{tr}\left(H_\varepsilon^{1/2}\right) = \operatorname{tr} dY = \frac{1}{2}\operatorname{tr}(Y^{-1}\,\mathrm{d}H_\varepsilon) = \operatorname{tr} dY = \frac{1}{2}\operatorname{tr}\left(H_\varepsilon^{-1/2}\,\mathrm{d}H\right), \\
\mathrm{d}H &= \frac{1}{p} S_2^{1/2}\Sigma_1^{1/2}(\mathrm{d}G_1 \cdot G_1^* + G_1 \cdot \mathrm{d}G_1^*)\Sigma_1^{1/2}S_2^{1/2}.
\end{aligned}
\tag{64}
$$

Insert $\mathrm{d}H$ into $\mathrm{d}f_\varepsilon$ and split into the two terms:

$$
\mathrm{d}f_\varepsilon = \frac{1}{2p}\operatorname{tr}\left(H_\varepsilon^{-1/2}S_2^{1/2}\Sigma_1^{1/2}\,\mathrm{d}G_1 \cdot G_1^*\,\Sigma_1^{1/2}S_2^{1/2}\right) + \frac{1}{2p}\operatorname{tr}\left(H_\varepsilon^{-1/2}S_2^{1/2}\Sigma_1^{1/2}\,G_1 \cdot \mathrm{d}G_1^*\,\Sigma_1^{1/2}S_2^{1/2}\right).
\tag{65}
$$

In the first term, move the last factor $G_1^*\Sigma_1^{1/2}S_2^{1/2}$ of the trace to the front, using $\operatorname{tr}(AB) = \operatorname{tr}(BA)$, so that $\mathrm{d}G_1$ stands at the end. The first term becomes

$$
\frac{1}{2p}\operatorname{tr}\left(G_1^*\underbrace{\Sigma_1^{1/2}S_2^{1/2}H_\varepsilon^{-1/2}S_2^{1/2}\Sigma_1^{1/2}}_{=:K}\,\mathrm{d}G_1\right).
\tag{66}
$$

$K$ is Hermitian, because $H_\varepsilon^{-1/2}$ is Hermitian and $K$ has the form $CH_\varepsilon^{-1/2}C^*$ with $C = \Sigma_1^{1/2}S_2^{1/2}$. So the first term is $\frac{1}{2p}\operatorname{tr}(G_1^*K\,\mathrm{d}G_1)$. The second term is the complex conjugate of the first, because $\operatorname{tr}(B^*) = \overline{\operatorname{tr}(B)}$ and $K^* = K$. Since $\frac{1}{2}(z + \overline{z}) = \operatorname{Re} z$,

$$
\mathrm{d}f_\varepsilon = \frac{1}{p}\operatorname{Re}\operatorname{tr}(G_1^*K\,\mathrm{d}G_1) = \langle \frac{1}{p}KG_1, \mathrm{d}G_1\rangle
\tag{67}
$$

for the real inner product $\langle A, B\rangle = \operatorname{Re}\operatorname{tr}(A^*B)$. So the gradient of $G_1 \mapsto f_\varepsilon$ is $\frac{1}{p}KG_1$. Its norm is

$$
\begin{aligned}
\left\|\frac{1}{p}KG_1\right\|_F^2 &= \frac{1}{p^2}\operatorname{tr}(KG_1G_1^*K) \\
&= \frac{1}{p^2}\operatorname{tr}\left(\Sigma_1^{1/2}S_2^{1/2}H_\varepsilon^{-1/2}\underbrace{S_2^{1/2}\Sigma_1^{1/2}G_1G_1^*\Sigma_1^{1/2}S_2^{1/2}}_{=pH}H_\varepsilon^{-1/2}S_2^{1/2}\Sigma_1^{1/2}\right) \\
&= \frac{1}{p}\operatorname{tr}\left(\Sigma_1^{1/2}S_2^{1/2}\,H_\varepsilon^{-1/2}HH_\varepsilon^{-1/2}\,S_2^{1/2}\Sigma_1^{1/2}\right).
\end{aligned}
\tag{68}
$$

The matrices $H$ and $H_\varepsilon$ commute, so

$$
\begin{aligned}
H_\varepsilon^{-1/2}HH_\varepsilon^{-1/2} &= U\operatorname{diag}\left((a_i + \varepsilon)^{-1/2}\right)U^*\,U\operatorname{diag}(a_i)U^*\,U\operatorname{diag}\left((a_i + \varepsilon)^{-1/2}\right)U^* \\
&= U\operatorname{diag}\left((a_i + \varepsilon)^{-1/2}\right)\operatorname{diag}(a_i)\operatorname{diag}\left((a_i + \varepsilon)^{-1/2}\right)U^* \\
&= U\operatorname{diag}(a_i/(a_i + \varepsilon))U^* \\
&= U\operatorname{diag}(a_i)U^*\,U\operatorname{diag}(1/(a_i + \varepsilon))U^* \\
&= H(H + \varepsilon I)^{-1}.
\end{aligned}
\tag{69}
$$

$H(H + \varepsilon I)^{-1}$ has eigenvalues $a/(a + \varepsilon) \in [0, 1)$, where $a \geq 0$ runs over the eigenvalues of $H$. Hence $H_\varepsilon^{-1/2}HH_\varepsilon^{-1/2} \leq I$, and since $\operatorname{tr}(CQC^*) \leq \operatorname{tr}(CC^*)$ for $Q \leq I$ (here $C = \Sigma_1^{1/2}S_2^{1/2}$),

$$
\left\|\frac{1}{p}KG_1\right\|_F^2 \leq \frac{1}{p}\operatorname{tr}\left(\Sigma_1^{1/2}S_2\Sigma_1^{1/2}\right) = \operatorname{tr}(\Sigma_1S_2)/p.
\tag{70}
$$

This holds for every $G_1$ and every $\varepsilon > 0$, and the right-hand side does not depend on $\varepsilon$.

**Bounding the variance by the gradient.** For a standard Gaussian vector $X$ in $\mathbb{R}^D$ and a $C^1$ function $g$, the Gaussian Poincaré inequality states $\mathrm{Var}(g(X)) \le \mathbb{E}\, \|\nabla g(X)\|^2$ ([24], Thm. 3.20). Write $G_1 = (X_R + iX_I)/\sqrt{2}$, where $X_R, X_I$ are real $d \times p$ matrices with independent $\mathcal{N}(0, 1)$ entries. This is a standard complex Gaussian matrix. Listing all $2dp$ entries of $X_R$ and $X_I$ in one column gives a standard Gaussian vector $X \in \mathbb{R}^{2dp}$. Define

$$g(X) := f_\varepsilon\left((X_R + iX_I)/\sqrt{2}\right). \tag{71}$$

For complex matrices $A = A_R + iA_I$ and $B = B_R + iB_I$,

$$A^*B = \left(A_R^\top - iA_I^\top\right)(B_R + iB_I) = \left(A_R^\top B_R + A_I^\top B_I\right) + i\left(A_R^\top B_I - A_I^\top B_R\right). \tag{72}$$

$$\operatorname{Re}\operatorname{tr}(A^*B) = \operatorname{tr}\left(A_R^\top B_R\right) + \operatorname{tr}\left(A_I^\top B_I\right). \tag{73}$$

That is, the sum of the products of the corresponding real entries of $A$ and $B$ plus the sum of the products of the corresponding imaginary entries. This is the usual dot product after listing all $2dp$ real and imaginary entries. So the gradient $\nabla f_\varepsilon = \frac{1}{p}KG_1$ of $f_\varepsilon$ computed above is also the Euclidean gradient with respect to the real and imaginary parts of $G_1$, i.e. its real and imaginary parts are the partial derivatives of $f_\varepsilon$ with respect to the real and imaginary parts of the entries of $G_1$. By the chain rule,

$$\begin{aligned}
\mathrm{d}g &= \mathrm{d}f_\varepsilon\left((X_R + iX_I)/\sqrt{2}\right) \\
&= \mathrm{d}f_\varepsilon(G_1) \quad \text{with } G_1 = (X_R + iX_I)/\sqrt{2} \\
&= \langle \nabla f_\varepsilon, \mathrm{d}G_1 \rangle \\
&= \langle \frac{1}{p}KG_1, \mathrm{d}G_1 \rangle \\
&= \langle \frac{1}{p}KG_1, (\mathrm{d}X_R + i\,\mathrm{d}X_I)/\sqrt{2} \rangle \\
&= \frac{1}{\sqrt{2}} \langle \frac{1}{p}KG_1, \mathrm{d}X_R + i\,\mathrm{d}X_I \rangle,
\end{aligned} \tag{74}$$

so $\nabla g(X) = \frac{1}{\sqrt{2}p}KG_1$, under $\mathbb{C}^{d \times p} \cong \mathbb{R}^{2dp}, P_R + iP_I \mapsto (P_R, P_I), \|P_R + iP_I\|_F = \|(P_R, P_I)\|_2$, and thus,

$$\|\nabla g\|^2 = \frac{1}{2}\left\|\frac{1}{p}KG_1\right\|_F^2 \le \operatorname{tr}(\Sigma_1 S_2)/(2p). \tag{75}$$

By the Poincaré inequality, and since $g(X)$ has the same law as $f_\varepsilon$ given $G_2$, for every $\varepsilon > 0$

$$\begin{aligned}
\mathrm{Var}(f_\varepsilon \mid G_2) &= \mathrm{Var}(f_\varepsilon(G_1)) \quad \text{with } G_2 \text{ fixed} \\
&= \mathrm{Var}\left(f_\varepsilon\left((X_R + iX_I)/\sqrt{2}\right)\right) \\
&= \mathrm{Var}(g(X)) \\
&\le \mathbb{E}\, \|\nabla g(X)\|^2 \\
&\le \frac{1}{2}\operatorname{tr}(\Sigma_1 S_2)/p.
\end{aligned} \tag{76}$$

**From $f_\varepsilon$ to $f$.** Our goal is to bound $\operatorname{Var}(f \mid G_2)$, and we know $\operatorname{Var}(f_\varepsilon \mid G_2) \leq \frac{1}{2} \operatorname{tr}(\Sigma_1 S_2)/p$ for every $\varepsilon > 0$. It remains to show that $\operatorname{Var}(f_\varepsilon \mid G_2) \to \operatorname{Var}(f \mid G_2)$ as $\varepsilon \to 0$. For $a \geq 0$,

$$\left(\sqrt{a+\varepsilon} - \sqrt{a}\right)^2 \leq \left(\sqrt{a+\varepsilon} - \sqrt{a}\right)\left(\sqrt{a+\varepsilon} + \sqrt{a}\right) = \varepsilon, \tag{77}$$

so $0 \leq \sqrt{a+\varepsilon} - \sqrt{a} \leq \sqrt{\varepsilon}$. Applying this to each of the $d$ eigenvalues $a$ of $H$ and summing gives $0 \leq f_\varepsilon - f \leq d\sqrt{\varepsilon}$ for every $G_1$.This shows that $f_\varepsilon$ converges to $f$ uniformly in $G_1$ as $\varepsilon \to 0$. Taking expectations ($\mathbb{E}\ S_2 = \Sigma_2$) gives $\mathbb{E}[\operatorname{Var}(f \mid G_2)] \leq \operatorname{tr}(\Sigma_1 \Sigma_2)/(2p)$. Since $\operatorname{tr}(S_1 S_2)^{1/2} = \operatorname{tr}(S_2 S_1)^{1/2}$, exchanging the roles gives $\mathbb{E}[\operatorname{Var}(f \mid G_1)] \leq \operatorname{tr}(\Sigma_1 \Sigma_2)/(2q)$. Adding the two bounds gives $\operatorname{Var}(f) \leq \frac{1}{2} \operatorname{tr}(\Sigma_1 \Sigma_2)\nu$. $\square$

**Lemma 1.17.** (The remainder): $\mathbb{E}\left[\Xi^2\right]^{1/2} \leq \beta \sqrt{\operatorname{tr}(\Sigma_1 \Sigma_2)/d}$.

*Proof.* Here $\lambda = (\lambda_1, ..., \lambda_d)$ are the eigenvalues of $H$ (Definition 4.7).

Let $B = \operatorname{diag}\left(\sqrt{\lambda}\right)U = QR$ with $Q$ unitary and $R$ upper triangular. Then $B^* B = R^* Q^* Q R = R^* R$, and directly $B^* B = U^* \operatorname{diag}(\lambda) U$. Hence $U^* \operatorname{diag}(\lambda) U = R^* R$. The $(j, j)$ entry of $R^* R$ is $\sum_{i \leq j} \left|R_{ij}\right|^2 \geq \left|R_{jj}\right|^2$, so

$$\ell_j^2 = \left|R_{jj}\right|^2 \leq (R^* R)_{jj} = (U^* \operatorname{diag}(\lambda) U)_{jj}. \tag{78}$$

The matrix $Z = \mathbb{E}_U[U^* \operatorname{diag}(\lambda) U]$ satisfies $V^* Z V = Z$ for every unitary $V$ by invariance of Haar measure. Taking $V = \operatorname{diag}(1, ..., 1, -1, 1, ..., 1)$ with the $-1$ in position $b$ gives $Z_{ab} = -Z_{ab} = 0$ for $a \neq b$, so $Z$ is diagonal. Let $V$ be the permutation matrix that swaps $e_a$ and $e_b$. Conjugating by $V$ swaps rows $a, b$ and columns $a, b$ of $Z$, so $(V^* Z V)_{aa} = Z_{bb}$. Hence $Z = cI$, and taking traces, $dc = \operatorname{tr}(Z) = \mathbb{E}_U \operatorname{tr}(U^* \operatorname{diag}(\lambda) U) = \operatorname{tr}(\operatorname{diag}(\lambda)) = \operatorname{tr} H$, so $Z = (\operatorname{tr} H/d)I$. Averaging the bound $\ell_j^2 \leq (U^* \operatorname{diag}(\lambda) U)_{jj}$ over $U$, and using the definition of $Z$ and the result $Z = (\operatorname{tr} H/d)I$, gives

$$\mathbb{E}_U \ell_j^2 \leq \mathbb{E}_U (U^* \operatorname{diag}(\lambda) U)_{jj} = Z_{jj} = \operatorname{tr}(H)/d. \tag{79}$$

Since $\operatorname{tr} H = \operatorname{tr}(S_1 S_2)$ with $S_1, S_2$ independent, $\mathbb{E}\ \ell_j^2 \leq \operatorname{tr}(\Sigma_1 \Sigma_2)/d$. We have $c_j > 0$, since every Gamma function in its definition (Definition 4.5) has a positive argument, and $a_j \geq 1$ by Lemma 1.15 (ii). Hence all $c_j(a_j - 1) \geq 0$, so Minkowski's inequality, i.e. the triangle inequality for the $L^2$ norm, applies to the sum $\Xi = \sum_j c_j(a_j - 1)\ell_j$ and to the nonnegative constants $c_j(a_j - 1)$ pulled out of the norm:

$$\|\Xi\|_{L^2} \leq \sum_j \left\|c_j(a_j - 1)\ell_j\right\|_{L^2} = \sum_j c_j(a_j - 1)\left\|\ell_j\right\|_{L^2}. \tag{80}$$

Averaging $\mathbb{E}_U \ell_j^2 \leq \operatorname{tr}(H)/d$ over the data, with $\mathbb{E} \operatorname{tr}(H) = \mathbb{E} \operatorname{tr}(S_1 S_2) = \operatorname{tr}(\Sigma_1 \Sigma_2)$ since $S_1, S_2$ are independent, gives $\left\|\ell_j\right\|_{L^2}^2 = \mathbb{E}\ \ell_j^2 \leq \operatorname{tr}(\Sigma_1 \Sigma_2)/d$ for each $j$. Hence

$$\|\Xi\|_{L^2} \leq \beta \sqrt{\operatorname{tr}(\Sigma_1 \Sigma_2)/d}, \tag{81}$$

which is the claim. $\square$

*Proof of Proposition 1.2.* **First bound.** Write $\hat{T} = \operatorname{tr}\left(H^{1/2}\right) + \Xi$. By the triangle inequality for the standard deviation, $\operatorname{Var}(X + Y)^{1/2} \leq \operatorname{Var}(X)^{1/2} + \operatorname{Var}(Y)^{1/2}$, so

$$\operatorname{Var}\left(\hat{T}\right)^{1/2} \leq \operatorname{Var}\left(\operatorname{tr}\left(H^{1/2}\right)\right)^{1/2} + \operatorname{Var}(\Xi)^{1/2}. \tag{82}$$

By Lemma 1.16, $\operatorname{Var}\left(\operatorname{tr}\left(H^{1/2}\right)\right)^{1/2} \leq \sqrt{\operatorname{tr}(\Sigma_1 \Sigma_2)\nu/2}$. By $\operatorname{Var}(\Xi) \leq \mathbb{E}[\Xi^2]$ and Lemma 1.17, $\operatorname{Var}(\Xi)^{1/2} \leq \beta\sqrt{\operatorname{tr}(\Sigma_1 \Sigma_2)/d}$. Hence

$$\operatorname{Var}\left(\hat{T}\right)^{1/2} \leq \sqrt{\operatorname{tr}(\Sigma_1 \Sigma_2)}\left(\sqrt{\nu/2} + \beta/\sqrt{d}\right). \tag{83}$$

Inserting $\beta \leq \left(d^2/2 + d^{3/2}\right)\nu$ from Lemma 1.15 (iii), so that $\beta/\sqrt{d} \leq \left(d^{3/2}/2 + d\right)\nu$, and squaring gives the first bound.

**Second bound.** Let $B = \sqrt{\nu/2} + \left(d^{3/2}/2 + d\right)\nu$ be the bracket. Since $p, q \geq d$, we have $\nu = 1/p + 1/q \leq 2/d$, hence $\sqrt{\nu} \leq \sqrt{2/d}$ and

$$\left(d^{3/2}/2 + d\right)\nu = \left(d^{3/2}/2 + d\right)\sqrt{\nu}\sqrt{\nu} \leq \sqrt{2/d}\left(d^{3/2}/2 + d\right)\sqrt{\nu} = \sqrt{2}\left(d/2 + \sqrt{d}\right)\sqrt{\nu}. \tag{84}$$

Therefore

$$\begin{aligned}
B &\leq \sqrt{\nu/2} + \sqrt{2}\left(d/2 + \sqrt{d}\right)\sqrt{\nu} \\
&= \sqrt{\nu}\left(1/\sqrt{2} + \sqrt{2}\left(d/2 + \sqrt{d}\right)\right) \\
&= \sqrt{\nu}\left(1/\sqrt{2} + 2/\sqrt{2}\left(d/2 + \sqrt{d}\right)\right) \\
&= \sqrt{\nu}\left(1 + 2\left(d/2 + \sqrt{d}\right)\right)/\sqrt{2} \\
&= \sqrt{\nu}\left(1 + d + 2\sqrt{d}\right)/\sqrt{2} \\
&= \sqrt{\nu}\left(1 + \sqrt{d}\right)^2/\sqrt{2}.
\end{aligned} \tag{85}$$

Since $d \geq 1$, $1 \leq \sqrt{d}$, so $\left(1 + \sqrt{d}\right)^2 \leq \left(2\sqrt{d}\right)^2 = 4d$ and $B \leq 4d\sqrt{\nu}/\sqrt{2}$, i.e. $B^2 \leq 8d^2\nu$. Finally, we bound $\operatorname{tr}(\Sigma_1 \Sigma_2)$. Here $\|\cdot\|$ is the largest eigenvalue. Write $\Sigma_1 = Q \operatorname{diag}(\mu) Q^*$ with $Q$ unitary and $\mu_i \leq \|\Sigma_1\|$. For every vector $x$ and $y = Q^* x$,

$$x^* \Sigma_1 x = x^* Q \operatorname{diag}(\mu) Q^* x = y^* \operatorname{diag}(\mu) y = \sum_i \mu_i |y_i|^2 \leq \|\Sigma_1\| \sum_i |y_i|^2 = \|\Sigma_1\| y^* y = \|\Sigma_1\| x^* x, \tag{86}$$

i.e. $x^*(\|\Sigma_1\| I - \Sigma_1)x \geq 0$. and this says $\Sigma_1 \leq \|\Sigma_1\| I$. Applying it to the vector $\Sigma_2^{1/2} x$,

$$x^* \Sigma_2^{1/2} \Sigma_1 \Sigma_2^{1/2} x \leq \|\Sigma_1\| x^* \Sigma_2 x, \quad \text{i.e.} \quad \Sigma_2^{1/2} \Sigma_1 \Sigma_2^{1/2} \leq \|\Sigma_1\| \Sigma_2. \tag{87}$$

If $A \leq B$, then $B - A$ is positive semi-definite, so its eigenvalues are $\geq 0$ and $\operatorname{tr}(B - A) \geq 0$, i.e. $\operatorname{tr} A \leq \operatorname{tr} B$. Hence

$$\operatorname{tr}(\Sigma_1 \Sigma_2) = \operatorname{tr}\left(\Sigma_2^{1/2} \Sigma_1 \Sigma_2^{1/2}\right) \leq \|\Sigma_1\| \operatorname{tr}(\Sigma_2) \leq d \|\Sigma_1\| \|\Sigma_2\|, \tag{88}$$

where the first equality is the cyclicity of the trace, and the last step holds because $\operatorname{tr}(\Sigma_2)$ is the sum of $d$ eigenvalues, each at most $\|\Sigma_2\|$. Together with the bound on $B^2$,

$$\operatorname{Var}\left(\hat{T}\right) \leq \operatorname{tr}(\Sigma_1 \Sigma_2) B^2 \leq 8d^3 \|\Sigma_1\| \|\Sigma_2\| \nu. \tag{89}$$

$\square$

## A.3 Singular covariance matrices

Up to now, $\Sigma_1$ and $\Sigma_2$ were assumed positive definite. We now show that Proposition 1.1 and Proposition 1.2 hold for all positive semi-definite $\Sigma_1, \Sigma_2$, by approximating them with the positive definite matrices $\Sigma_i + \varepsilon I$. The only difficulty is to control the weights $\ell_j$ when $H$ is singular. We do this in three short lemmas, then pass to the limit.

**Conventions.** Order the eigenvalues $\lambda_1 \geq ... \geq \lambda_d \geq 0$ of $H$ decreasingly. This does not change the law of $\hat{T}$: reordering $\lambda$ by a permutation matrix $P$ replaces $U$ by $P^\top U$, which is again Haar distributed. Let $k$ be the number of positive $\lambda_i$, so that $\lambda_1, ..., \lambda_k > 0 = \lambda_{k+1} = ... = \lambda_d$, and let $U_k$ be the leading $k \times k$ block of $U$. Let $a_i(\lambda) = \operatorname{diag}\left(\sqrt{\lambda}\right) U e_i$ be the columns of $B = \operatorname{diag}\left(\sqrt{\lambda}\right) U$. Since $U^* \operatorname{diag}(\lambda) U = B^* B$ has the entries $a_r^* a_s$, this is the Gram matrix of the columns. Let $\Delta_j(\lambda, U) = \det\left[a_r^* a_s\right]_{r,s=1}^j = \det\left[\left(U^* \operatorname{diag}(\lambda) U\right)_{rs}\right]_{r,s=1}^j$, the determinant of the Gram matrix of $a_1, ..., a_j$, with $\Delta_0 = 1$.

**Definition 1.18.** $\ell_j(\lambda, U) = \sqrt{\Delta_j / \Delta_{j-1}}$ *if* $\Delta_{j-1} > 0$*, and* $\ell_j(\lambda, U) = 0$ *otherwise.*

For $\lambda > 0$ all $\Delta_j > 0$, and by (1.5) $\ell_j$ is the Cholesky diagonal $\delta_j(U^* \operatorname{diag}(\lambda) U)$ used before.

**Lemma 1.19.** *Let* $U_k$ *be invertible. Then* $\Delta_j > 0$ *for* $j \leq k$ *and* $\Delta_j = 0$ *for* $j > k$*, and every QR decomposition* $B = QR$ *satisfies* $\left|R_{jj}\right| = \ell_j(\lambda, U)$ *for all* $j$*. In particular* $\hat{T}$ *does not depend on the choice of the QR decomposition.*

*Proof.* For $j \leq k$, the first $k$ coordinates of $a_1, ..., a_j$ are columns of $\operatorname{diag}\left(\sqrt{\lambda_1}, ..., \sqrt{\lambda_k}\right) U_k$, which is invertible. So $a_1, ..., a_j$ are independent and their Gram determinant is positive. For $j > k$, $B$ has rank $k$, so any $j$ columns are dependent and $\Delta_j = 0$.

Now let $B = QR$ and let $R_j$ be the leading $j \times j$ block of $R$. Then $B^* B = R^* R$. For $r, s \leq j$, the entries of this matrix are $(R^* R)_{rs} = \sum_i \overline{R_{ir}} R_{is}$, and since $R$ is upper triangular, $R_{ir} = 0$ for $i > r$, so only the terms with $i \leq j$ survive. Hence the leading $j \times j$ block of $R^* R$ is $R_j^* R_j$, and

$$\Delta_j = \det\left[(B^* B)_{rs}\right]_{r,s \leq j} = \det\left(R_j^* R_j\right) = \left|\det R_j\right|^2 = \prod_{i \leq j} |R_{ii}|^2, \tag{90}$$

where the last step uses that $R_j$ is upper triangular, so its determinant is the product of its diagonal entries. For $j \leq k$ this gives $\left|R_{jj}\right|^2 = \Delta_j / \Delta_{j-1} = \ell_j^2$. For $j > k$: $R$ has rank $k$, and its first $k$ columns are independent and have only zeros below row $k$ ($R_k$ is invertible and $R$ is upper triangular). Hence every other column is a combination of them and also has zeros below row $k$, so $R_{jj} = 0 = \ell_j$. $\square$

**Lemma 1.20.** (Continuity of the weights): *Let* $U_k$ *be invertible. Then* $\ell_j(\lambda', U) \to \ell_j(\lambda, U)$ *as* $\lambda' \to \lambda$*, for every* $j$*.*

*Proof.* The entries of $U^* \operatorname{diag}(\lambda') U$ are linear in $\lambda'$, so every $\Delta_j$ is a polynomial in $\lambda'$, hence continuous.

*Case* $j \leq k$*.* By Lemma 1.19, $\Delta_{j-1}(\lambda) > 0$, because $j - 1 < k$. Since $\Delta_{j-1}$ is continuous, $\Delta_{j-1}(\lambda') > 0$ for $\lambda'$ near $\lambda$, so $\ell_j(\lambda')^2 = \Delta_j(\lambda') / \Delta_{j-1}(\lambda')$ there. This is a ratio of continuous functions with positive denominator, hence continuous at $\lambda$.

*Case* $j > k$*.* Here $\ell_j(\lambda, U) = 0$. Let $D_j(\lambda')$ be the Gram determinant of $a_1(\lambda'), ..., a_k(\lambda'), a_j(\lambda')$. We claim that near $\lambda$

$$\ell_j(\lambda', U)^2 \leq D_j(\lambda') / \Delta_k(\lambda'). \tag{91}$$

If $\Delta_{j-1}(\lambda') = 0$, the left-hand side is $0$. Otherwise, using $\operatorname{vol}(v_1, ..., v_r)^2 = \det[v_a^* v_b]_{a,b=1}^r$ and $\operatorname{vol}(v_1, ..., v_r) = \operatorname{vol}(v_1, ..., v_{r-1}) \operatorname{dist}(v_r, \operatorname{span}(v_1, ..., v_{r-1}))$,

$$
\begin{aligned}
\ell_j^2 &= \Delta_j/\Delta_{j-1} \\
&= \frac{\operatorname{vol}\left(a_1, ..., a_j\right)^2}{\operatorname{vol}\left(a_1, ..., a_{j-1}\right)^2} \\
&= \operatorname{dist}\left(a_j, \operatorname{span}\left(a_1, ..., a_{j-1}\right)\right)^2 \\
&\leq \operatorname{dist}\left(a_j, \operatorname{span}(a_1, ..., a_k)\right)^2 \\
&= \frac{\operatorname{vol}\left(a_1, ..., a_k, a_j\right)^2}{\operatorname{vol}\left(a_1, ..., a_k\right)^2} \\
&= \frac{\det[a_r^* a_s]_{r,s\in\{1,...,k,j\}}}{\det[a_r^* a_s]_{r,s=1}^k} \\
&= D_j/\Delta_k.
\end{aligned}
\tag{92}
$$

As $\lambda' \to \lambda$, $D_j(\lambda') \to D_j(\lambda) = 0$ (these are $k+1$ columns of a rank-$k$ matrix) and $\Delta_k(\lambda') \to \Delta_k(\lambda) > 0$. Hence $0 \leq \ell_j(\lambda', U) \to 0$. For $k = 0$ we have $\Delta_0 = 1$ and $D_j = \left\|a_j\right\|^2 \to 0$. □

**Lemma 1.21.** *The set of $U \in \mathrm{U}(d)$ with $\det U_k = 0$ has Haar measure zero.*

*Proof.* $U \mapsto \det U_k$ is real-analytic on the connected manifold $\mathrm{U}(d)$ and not identically zero, as it equals 1 at $U = I$. The zero set of such a function has measure zero. □

**The perturbed estimator.** Let $X_i, Y_j$ be the samples and $U$ the Haar unitary of $\hat{T}$. Let $N_i, N_j'$ be independent standard Gaussian vectors, independent of $X_i, Y_j, U$, and put $X_i^\varepsilon = X_i + \sqrt{\varepsilon} N_i$, $Y_j^\varepsilon = Y_j + \sqrt{\varepsilon} N_j'$. These are independent samples from $\mathcal{N}(\mu_i, \Sigma_i^\varepsilon)$ with $\Sigma_i^\varepsilon = \Sigma_i + \varepsilon I$ positive definite. Let $S_1^\varepsilon, S_2^\varepsilon$ be the complex sample covariances of Definition 4.6 computed from $(X^\varepsilon, Y^\varepsilon)$, let $H^\varepsilon = (S_2^\varepsilon)^{1/2} S_1^\varepsilon (S_2^\varepsilon)^{1/2}$ with eigenvalues $\lambda_1^\varepsilon \geq ... \geq \lambda_d^\varepsilon$, and let $\ell_j^\varepsilon = \ell_j(\lambda^\varepsilon, U)$ be computed with the same Haar unitary $U$. The perturbed estimator is

$$
\hat{T}^\varepsilon = \sum_{i=1}^d \sqrt{\lambda_i^\varepsilon} + \sum_{j=1}^d c_j \left(a_j - 1\right) \ell_j^\varepsilon. \tag{93}
$$

**Lemma 1.22.** (Convergence of the perturbed estimator): *$\hat{T}^\varepsilon \to \hat{T}$ almost surely as $\varepsilon \to 0$.*

*Proof.* The Helmert contrasts, the vectors $z_k, w_k$ and the matrices $S_1, S_2$ are continuous functions of the data, and $X^\varepsilon \to X$, $Y^\varepsilon \to Y$. So $S_i^\varepsilon \to S_i$, and since the square root is continuous on positive semi-definite matrices, $H^\varepsilon = (S_2^\varepsilon)^{1/2} S_1^\varepsilon (S_2^\varepsilon)^{1/2} \to H$. By Weyl's inequality, $|\lambda_i^\varepsilon - \lambda_i| \leq \|H^\varepsilon - H\|_{\mathsf{op}} \to 0$ for every $i$, so $\lambda^\varepsilon \to \lambda$.

So far, we have shown that $\lambda^\varepsilon \to \lambda$, which gives the convergence of the first sum $\sum_i \sqrt{\lambda_i^\varepsilon}$ in $\hat{T}^\varepsilon$. It remains to show that $\ell_j(\lambda^\varepsilon, U) \to \ell_j(\lambda, U)$ in the second sum. Recall that $\ell_j(\lambda, U) = \sqrt{\Delta_j/\Delta_{j-1}}$ is built from the Gram determinants of the columns of $\operatorname{diag}\left(\sqrt{\lambda}\right)U$ (Definition 1.18), so these numbers depend only on $\lambda^\varepsilon$ and on the Haar unitary $U$, which is independent of the data. We show that these converge too, for almost every $U$, by looking at one realization of the data at a time. Fix a realization of the data. Then $\lambda^\varepsilon \to \lambda$, and $k$, the number of positive entries of $\lambda$, is determined. The rotation $U$ does not depend on the data, so by Lemma 1.21, with probability one over $U$ the block $U_k$ is invertible. For every such $U$, Lemma 1.20 gives

$$
\ell_j(\lambda^\varepsilon, U) \to \ell_j(\lambda, U) \quad \text{for all } j. \tag{94}
$$

Given the data, this holds with probability one over $U$. Averaging over the data (law of total probability), $\mathbb{P}(\text{convergence}) = \mathbb{E}_{\text{data}}[\mathbb{P}(\text{convergence} \mid \text{data})] = \mathbb{E}_{\text{data}}[1] = 1$.The coefficients $c_j, a_j$ depend only on $d, p, q$ and $\sqrt{\cdot}$ is continuous, hence

$$
\begin{aligned}
\hat{T}^{\varepsilon} &= \sum_i \sqrt{\lambda_i^{\varepsilon}} + \sum_j c_j (a_j - 1) \ell_j(\lambda^{\varepsilon}, U) \\
&\to \sum_i \sqrt{\lambda_i} + \sum_j c_j (a_j - 1) \ell_j(\lambda, U) \\
&= \hat{T} \text{ almost surely.}
\end{aligned}
\tag{95}
$$

□

**Lemma 1.23.** (Singular covariance matrices): *Let $n, m \geq 2d + 1$ and let $\Sigma_1, \Sigma_2$ be positive semi-definite. Then $\mathbb{E}\left[\hat{T}\right] = T(\Sigma_1, \Sigma_2)$ and the bounds of Proposition 1.2 hold.*

*Proof.* Let $\mathcal{B}(\Sigma_1, \Sigma_2) = \operatorname{tr}(\Sigma_1 \Sigma_2) \left( \sqrt{\nu/2} + \left( d^{3/2}/2 + d \right) \nu \right)^2$. By the positive definite case, $\mathbb{E}\left[\hat{T}^{\varepsilon}\right] = T(\Sigma_1^{\varepsilon}, \Sigma_2^{\varepsilon})$ and $\operatorname{Var}\left(\hat{T}^{\varepsilon}\right) \leq \mathcal{B}(\Sigma_1^{\varepsilon}, \Sigma_2^{\varepsilon})$. For $\varepsilon \leq 1$ we have $\operatorname{tr}(\Sigma_1^{\varepsilon} \Sigma_2^{\varepsilon}) = \operatorname{tr}(\Sigma_1 \Sigma_2) + \varepsilon \operatorname{tr}(\Sigma_1) + \varepsilon \operatorname{tr}(\Sigma_2) + \varepsilon^2 d \leq M := \operatorname{tr}(\Sigma_1 \Sigma_2) + \operatorname{tr}(\Sigma_1) + \operatorname{tr}(\Sigma_2) + d$, so

$$
\mathcal{B}(\Sigma_1^{\varepsilon}, \Sigma_2^{\varepsilon}) \leq M \left( \sqrt{\nu/2} + \left( d^{3/2}/2 + d \right) \nu \right)^2 \tag{96}
$$

and, with $\alpha_1, ..., \alpha_d \geq 0$ the eigenvalues of $(\Sigma_1^{\varepsilon})^{1/2} \Sigma_2^{\varepsilon} (\Sigma_1^{\varepsilon})^{1/2}$,

$$
T(\Sigma_1^{\varepsilon}, \Sigma_2^{\varepsilon}) = \sum_{i=1}^{d} \sqrt{\alpha_i} \leq \sqrt{d \sum_{i=1}^{d} \alpha_i} = \sqrt{d \operatorname{tr}(\Sigma_1^{\varepsilon} \Sigma_2^{\varepsilon})} \leq \sqrt{dM}, \tag{97}
$$

where the inequality is Cauchy–Schwarz and the second equality is cyclicity of the trace. These bounds depend only on $d$, $\nu$, $\Sigma_1$, $\Sigma_2$. By Lemma 1.22, $\hat{T}^{\varepsilon} \to \hat{T}$ almost surely. For all $\varepsilon \leq 1$,

$$
\begin{aligned}
\mathbb{E}\left[ \left( \hat{T}^{\varepsilon} \right)^2 \right] &= \operatorname{Var}\left( \hat{T}^{\varepsilon} \right) + \mathbb{E}\left[ \hat{T}^{\varepsilon} \right]^2 \\
&= \operatorname{Var}\left( \hat{T}^{\varepsilon} \right) + T(\Sigma_1^{\varepsilon}, \Sigma_2^{\varepsilon})^2 \\
&\leq \mathcal{B}(\Sigma_1^{\varepsilon}, \Sigma_2^{\varepsilon}) + T(\Sigma_1^{\varepsilon}, \Sigma_2^{\varepsilon})^2 \\
&\leq M \left( \sqrt{\nu/2} + \left( d^{3/2}/2 + d \right) \nu \right)^2 + dM =: C.
\end{aligned}
\tag{98}
$$

Write $X := \hat{T}^{\varepsilon}$. For $K > 0$ and all $\varepsilon \leq 1$,

$$
\mathbb{E}\left[ |X| \mathbf{1}_{|X| > K} \right] \leq \mathbb{E}\left[ X^2/K \cdot \mathbf{1}_{|X| > K} \right] \leq \mathbb{E}[X^2/K] = \mathbb{E}[X^2]/K \leq C/K. \tag{99}
$$

The right-hand side does not depend on $\varepsilon$ and tends to 0 as $K \to \infty$, so $\left( \hat{T}^{\varepsilon} \right)_{\varepsilon \leq 1}$ is uniformly integrable.

*Mean.* By Lemma 1.22, $\hat{T}^{\varepsilon} \to \hat{T}$ almost surely, hence in probability. By Fatou's lemma and Cauchy–Schwarz,

$$
\begin{aligned}
\mathbb{E}\left[\left|\hat{T}\right|\right] &= \mathbb{E}\left[\lim_{\varepsilon \to 0}\left|\hat{T}^{\varepsilon}\right|\right] \\
&\leq \liminf_{\varepsilon \to 0} \mathbb{E}\left[\left|\hat{T}^{\varepsilon}\right|\right] \\
&\leq \liminf_{\varepsilon \to 0} \mathbb{E}\left[\left(\hat{T}^{\varepsilon}\right)^2\right]^{1/2} \\
&\leq \sqrt{C},
\end{aligned}
\tag{100}
$$

so $\hat{T} \in L^1$. Since $\left(\hat{T}^{\varepsilon}\right)_{\varepsilon \leq 1}$ is uniformly integrable, Vitali's convergence theorem gives $\hat{T}^{\varepsilon} \to \hat{T}$ in $L^1$, so $\left|\mathbb{E}\left[\hat{T}^{\varepsilon}\right] - \mathbb{E}\left[\hat{T}\right]\right| \leq \mathbb{E}\left[\left|\hat{T}^{\varepsilon} - \hat{T}\right|\right] \to 0$. Hence

$$
\mathbb{E}\left[\hat{T}\right] = \lim_{\varepsilon \to 0} \mathbb{E}\left[\hat{T}^{\varepsilon}\right] = \lim_{\varepsilon \to 0} T(\Sigma_1^{\varepsilon}, \Sigma_2^{\varepsilon}) = T(\Sigma_1, \Sigma_2). \tag{101}
$$

Here the second equality is the positive definite case, and the last one is continuity of $T(\Sigma_1, \Sigma_2) = \operatorname{tr}\left(\left(\Sigma_1^{1/2} \Sigma_2 \Sigma_1^{1/2}\right)^{1/2}\right)$ on positive semi-definite matrices.

*Variance.* By Fatou's lemma, $\mathbb{E}\left[\hat{T}^2\right] \leq \liminf \mathbb{E}\left[\left(\hat{T}^{\varepsilon}\right)^2\right]$, so

$$
\begin{aligned}
\operatorname{Var}\left(\hat{T}\right) &= \mathbb{E}\left[\hat{T}^2\right] - \mathbb{E}\left[\hat{T}\right]^2 \\
&= \mathbb{E}\left[\lim_{\varepsilon \to 0}\left(\hat{T}^{\varepsilon}\right)^2\right] - \mathbb{E}\left[\hat{T}\right]^2 \\
&\leq \liminf_{\varepsilon \to 0} \mathbb{E}\left[\left(\hat{T}^{\varepsilon}\right)^2\right] - \mathbb{E}\left[\hat{T}\right]^2 \quad \text{(Fatou)} \\
&= \liminf_{\varepsilon \to 0}\left(\mathbb{E}\left[\left(\hat{T}^{\varepsilon}\right)^2\right] - \mathbb{E}\left[\hat{T}\right]^2\right) \\
&= \liminf_{\varepsilon \to 0}\left(\mathbb{E}\left[\left(\hat{T}^{\varepsilon}\right)^2\right] - \mathbb{E}\left[\hat{T}^{\varepsilon}\right]^2\right) \\
&= \liminf_{\varepsilon \to 0} \operatorname{Var}\left(\hat{T}^{\varepsilon}\right).
\end{aligned}
\tag{102}
$$

By the positive definite case applied to $\Sigma_i^{\varepsilon}$, for all $\varepsilon > 0$

$$
\operatorname{Var}\left(\hat{T}^{\varepsilon}\right) \leq \mathcal{B}(\Sigma_1^{\varepsilon}, \Sigma_2^{\varepsilon}) \leq 8d^3 \|\Sigma_1^{\varepsilon}\| \|\Sigma_2^{\varepsilon}\| \nu. \tag{103}
$$

Taking $\liminf_{\varepsilon \to 0}$, with $\operatorname{tr}(\Sigma_1^{\varepsilon} \Sigma_2^{\varepsilon}) \to \operatorname{tr}(\Sigma_1 \Sigma_2)$ and $\|\Sigma_i^{\varepsilon}\| = \|\Sigma_i\| + \varepsilon \to \|\Sigma_i\|$, we get

$$
\operatorname{Var}\left(\hat{T}\right) \leq \liminf_{\varepsilon \to 0} \operatorname{Var}\left(\hat{T}^{\varepsilon}\right) \leq \mathcal{B}(\Sigma_1, \Sigma_2) \leq 8d^3 \|\Sigma_1\| \|\Sigma_2\| \nu. \tag{104}
$$

Together with the *Mean* step, this proves Lemma 1.23. $\square$

## A.4 Results for $\widehat{W}_2^2$

*Proof of Theorem 4.2.* $\hat{\mu}_1 - \hat{\mu}_2 \sim \mathcal{N}(\mu_1 - \mu_2, \Sigma_1/n + \Sigma_2/m)$, so $\mathbb{E}\, \|\hat{\mu}_1 - \hat{\mu}_2\|^2 = \|\mu_1 - \mu_2\|^2 + \operatorname{tr}(\Sigma_1)/n + \operatorname{tr}(\Sigma_2)/m$, and the two correction terms remove the last two summands. Each $\hat{\Sigma}_i$ is unbiased for $\Sigma_i$, and $\mathbb{E}\left[\hat{T}\right] = T(\Sigma_1, \Sigma_2)$ by Proposition 1.1. Linearity of expectation and 1 give the claim. $\square$

*Proof of Theorem 4.3.* Write $\widehat{W}_2^2 = \|\hat{\mu}_1 - \hat{\mu}_2\|^2 + (1 - 1/n) \operatorname{tr}\left(\hat{\Sigma}_1\right) + (1 - 1/m) \operatorname{tr}\left(\hat{\Sigma}_2\right) - 2\hat{T}$. All four terms are in $L^2$ (Proposition 1.2 for the last), and by Minkowski's inequality $\operatorname{Var}\left(\sum_i Y_i\right)^{1/2} \leq \sum_i \operatorname{Var}(Y_i)^{1/2}$, whatever the dependence between the terms. We bound each standard deviation.

*First term.* Let $g_1, g_2 \sim \mathcal{N}(0, I)$ be independent. Then

$$
\begin{aligned}
\hat{\mu}_1 &\stackrel{d}{=} \mu_1 + (\Sigma_1/n)^{1/2} g_1, \\
\hat{\mu}_2 &\stackrel{d}{=} \mu_2 + (\Sigma_2/m)^{1/2} g_2, \\
\hat{\mu}_1 - \hat{\mu}_2 &\stackrel{d}{=} \delta + (\Sigma_1/n)^{1/2} g_1 - (\Sigma_2/m)^{1/2} g_2 \stackrel{d}{=} \delta + \Sigma_\Delta^{1/2} g,
\end{aligned}
\tag{105}
$$

where the last step holds because $g_1$, $g_2$ are independent, so $\mathrm{Cov}\left((\Sigma_1/n)^{1/2} g_1 - (\Sigma_2/m)^{1/2} g_2\right) = \Sigma_1/n + \Sigma_2/m = \Sigma_\Delta = \mathrm{Cov}\left(\Sigma_\Delta^{1/2} g\right)$, and Gaussians with equal mean and covariance have equal law. With $g \sim \mathcal{N}(0, I)$ this gives

$$
\begin{aligned}
\|\hat{\mu}_1 - \hat{\mu}_2\|^2 &\stackrel{d}{=} \left\|\delta + \Sigma_\Delta^{1/2} g\right\|^2 \\
&= \left(\delta + \Sigma_\Delta^{1/2} g\right)^T \left(\delta + \Sigma_\Delta^{1/2} g\right) \\
&= \|\delta\|^2 + 2\delta^T \Sigma_\Delta^{1/2} g + g^T \Sigma_\Delta^{1/2} \Sigma_\Delta^{1/2} g \\
&= \|\delta\|^2 + 2\delta^T \Sigma_\Delta^{1/2} g + g^T \Sigma_\Delta g.
\end{aligned}
\tag{106}
$$

Write $L := 2\delta^T \Sigma_\Delta^{1/2} g$ and $Q := g^T \Sigma_\Delta g$, and $w := \Sigma_\Delta^{1/2} \delta$, so that $L = 2 \sum_i w_i g_i$. Then $\mathbb{E}[L] = 0$ and

$$
\mathrm{Var}(L) = \mathbb{E}\left[\left(2\delta^T \Sigma_\Delta^{1/2} g\right)^2\right] = 4\delta^T \Sigma_\Delta^{1/2} \, \mathbb{E}[g g^T] \Sigma_\Delta^{1/2} \delta = 4\delta^T \Sigma_\Delta \delta
\tag{107}
$$

and

$$
\begin{aligned}
\mathrm{Cov}(L, Q) &= \mathbb{E}[LQ] - \mathbb{E}[L] \, \mathbb{E}[Q] \\
&= \mathbb{E}[LQ] \\
&= \mathbb{E}\left[\left(2 \sum_i w_i g_i\right) \left(\sum_{j,k} (\Sigma_\Delta)_{jk} g_j g_k\right)\right] \\
&= 2 \sum_{i,j,k} w_i (\Sigma_\Delta)_{jk} \, \mathbb{E}[g_i g_j g_k] \\
&= 0,
\end{aligned}
\tag{108}
$$

The last step holds because $g$ and $-g$ have the same law, so $\mathbb{E}[g_i g_j g_k] = \mathbb{E}[(-g_i)(-g_j)(-g_k)] = -\mathbb{E}[g_i g_j g_k]$, hence $\mathbb{E}[g_i g_j g_k] = 0$ for all $i, j, k$.

*Variance of $Q$.* Let $\Sigma_\Delta = V \, \mathrm{diag}(s_1, ..., s_d) V^T$ with $V$ orthogonal and $s_i \geq 0$ the eigenvalues of $\Sigma_\Delta$. Then $g' := V^T g \sim \mathcal{N}(0, V^T V) = \mathcal{N}(0, I)$, so $g'_1, ..., g'_d$ are independent standard normals, and

$$
Q = g^T V \, \mathrm{diag}(s_1, ..., s_d) V^T g = g'^T \, \mathrm{diag}(s_1, ..., s_d) g' = \sum_{i=1}^d s_i g_i'^2,
\tag{109}
$$

$$
\mathrm{Var}(Q) = \sum_{i=1}^d s_i^2 \, \mathrm{Var}(g_i'^2) = 2 \sum_{i=1}^d s_i^2 = 2 \, \mathrm{tr}(\Sigma_\Delta^2),
\tag{110}
$$

using $\mathrm{Var}(g_i'^2) = \mathbb{E}[g_i'^4] - 1 = 3 - 1 = 2$.

By Definition 4.6, $\xi_k = \sum_{i=1}^n h_{ki} X_i$ with

$$h_{ki} := \begin{cases} 1/\sqrt{k(k+1)} & i \leq k \\ -k/\sqrt{k(k+1)} & i = k+1, \\ 0 & i > k+1 \end{cases} \quad k = 1, ..., n-1. \tag{111}$$

Let $O := (h_{ki})_{k,i} \in \mathbb{R}^{(n-1) \times n}$ and $X := [X_1, ..., X_n] \in \mathbb{R}^{d \times n}$, so that $\xi_k = X O_{k,\cdot}^T$ with $O_{k,\cdot}$ the $k$-th row of $O$. As shown in the proof of Lemma 1.24, $\sum_i h_{ki} = 0$, $\sum_i h_{ki}^2 = 1$ and $\sum_i h_{ki} h_{li} = 0$ for $k < l$, i.e. the rows of $O$ are orthogonal to $\mathbf{1} = (1, ..., 1)^T$ and orthonormal.

Let $M := \binom{O}{\mathbf{1}^T/\sqrt{n}} \in \mathbb{R}^{n \times n}$, i.e. $O$ with the row $\mathbf{1}^T/\sqrt{n}$ appended. Its rows are orthonormal, since $\left\| \mathbf{1}/\sqrt{n} \right\| = 1$ and $\mathbf{1}$ is orthogonal to every $O_{k,\cdot}$, so $M M^T = I$. As $M$ is square, $M M^T = I$ gives $(\det M)^2 = 1$, so $M$ is invertible, and multiplying $M M^T = I$ from the left by $M^{-1}$ gives $M^T = M^{-1} M M^T = M^{-1}$. Hence $M^T M = M^{-1} M = I$. Since $\left(M^T M\right)_{ab} = \sum_{k=1}^n M_{ka} M_{kb}$, we have $M^T M = \sum_{k=1}^n r_k^T r_k$ with the rows $r_k \in \mathbb{R}^{1 \times n}$ of $M$, which gives $I = M^T M = \sum_{k=1}^{n-1} O_{k,\cdot}^T O_{k,\cdot} + (\mathbf{1}/\sqrt{n})(\mathbf{1}/\sqrt{n})^T = O^T O + \mathbf{1}\mathbf{1}^T/n$. Therefore

$$\begin{aligned}
(n-1)\hat{\Sigma}_1 &= \sum_{i=1}^n (X_i - \bar{X})(X_i - \bar{X})^T \\
&= (X - \bar{X}\mathbf{1}^T)(X - \bar{X}\mathbf{1}^T)^T && \text{(columns of } X - \bar{X}\mathbf{1}^T \text{ are } X_i - \bar{X}) \\
&= (X(I - \mathbf{1}\mathbf{1}^T/n))(X(I - \mathbf{1}\mathbf{1}^T/n))^T && (\ \bar{X} = X\mathbf{1}/n\ ) \\
&= (X O^T O)(X O^T O)^T && (\ I - \mathbf{1}\mathbf{1}^T/n = O^T O\ ) \\
&= X O^T (O O^T) O X^T \\
&= X O^T O X^T && (\ O O^T = I\ ) \\
&= \sum_{k=1}^{n-1} \left(X O_{k,\cdot}^T\right)\left(X O_{k,\cdot}^T\right)^T \\
&= \sum_{k=1}^{n-1} \xi_k \xi_k^T, && (\ \xi_k = X O_{k,\cdot}^T\ )
\end{aligned}$$

so $(n-1)\operatorname{tr}\left(\hat{\Sigma}_1\right) = \sum_k \|\xi_k\|^2$. By Lemma 1.24, $\xi_k \sim \mathcal{N}(0, \Sigma_1)$. For $g \sim \mathcal{N}(0, I)$, $\Sigma_1^{1/2} g$ is Gaussian with mean $0$ and covariance $\Sigma_1^{1/2} I \Sigma_1^{1/2} = \Sigma_1$, so $\xi_k \overset{d}{=} \Sigma_1^{1/2} g$. Let $\Sigma_1 = V \operatorname{diag}(s_1, ..., s_d) V^T$ be an eigendecomposition with $V$ orthogonal and $g' := V^T g \sim \mathcal{N}(0, I)$. Then

$$
\begin{aligned}
\mathrm{Var}\left(\|\xi_k\|^2\right) &= \mathrm{Var}\left(\left\|\Sigma_1^{1/2} g\right\|^2\right) && (\ \xi_k \overset{d}{=} \Sigma_1^{1/2} g\ ) \\
&= \mathrm{Var}\left(g^T \Sigma_1^{1/2} \Sigma_1^{1/2} g\right) && (\ \Sigma_1^{1/2} \text{ symmetric}) \\
&= \mathrm{Var}\left(g^T \Sigma_1 g\right) \\
&= \mathrm{Var}\left(g^T V \ \mathrm{diag}(s_1, ..., s_d) V^T g\right) && (\text{eigendecomposition}) \\
&= \mathrm{Var}\left(g'^T \ \mathrm{diag}(s_1, ..., s_d) g'\right) && (\ g' = V^T g\ ) \\
&= \mathrm{Var}\left(\sum_{i=1}^{d} s_i g_i'^2\right) \\
&= \sum_{i=1}^{d} s_i^2 \,\mathrm{Var}\left(g_i'^2\right) && (\ g_i' \text{ independent}) \\
&= \sum_{i=1}^{d} 2 s_i^2 && (\ \mathrm{Var}\left(g_i'^2\right) = 2\ ) \\
&= 2\,\mathrm{tr}\left(\Sigma_1^2\right).
\end{aligned}
\tag{112}
$$

Hence

$$
\begin{aligned}
\mathrm{Var}\left(\left(1 - \frac{1}{n}\right) \mathrm{tr}\left(\hat{\Sigma}_1\right)\right) &= \left(\frac{n-1}{n}\right)^2 \mathrm{Var}\left(\mathrm{tr}\left(\hat{\Sigma}_1\right)\right) && (\ \mathrm{Var}(cX) = c^2\,\mathrm{Var}(X)\ ) \\
&= \left(\frac{n-1}{n}\right)^2 \mathrm{Var}\left(\frac{1}{n-1} \sum_{k=1}^{n-1} \|\xi_k\|^2\right) \\
&= \left(\frac{n-1}{n}\right)^2 \frac{1}{(n-1)^2} \sum_{k=1}^{n-1} \mathrm{Var}\left(\|\xi_k\|^2\right) && (\ \xi_k \text{ independent}) \\
&= \left(\frac{n-1}{n}\right)^2 \frac{1}{(n-1)^2} (n-1) \cdot 2\,\mathrm{tr}\left(\Sigma_1^2\right) && (\ \mathrm{Var}\left(\|\xi_k\|^2\right) = 2\,\mathrm{tr}\left(\Sigma_1^2\right)\ ) \\
&= \left(\frac{n-1}{n}\right)^2 \cdot \frac{2\,\mathrm{tr}\left(\Sigma_1^2\right)}{n-1} \\
&\leq \frac{2\,\mathrm{tr}\left(\Sigma_1^2\right)}{n},
\end{aligned}
\tag{113}
$$

and likewise for the second sample.

We now collect the results. The four standard deviations are

$$
\begin{aligned}
\mathrm{Var}\left(\|\hat{\mu}_1 - \hat{\mu}_2\|^2\right)^{\frac{1}{2}} &= (\mathrm{Var}(L) + \mathrm{Var}(Q))^{\frac{1}{2}} = \sqrt{4 \delta^T \Sigma_\Delta \delta + 2\,\mathrm{tr}\left(\Sigma_\Delta^2\right)}, \\
\mathrm{Var}\left(\left(1 - \frac{1}{n}\right) \mathrm{tr}\left(\hat{\Sigma}_1\right)\right)^{\frac{1}{2}} &\leq \sqrt{\frac{2\,\mathrm{tr}\left(\Sigma_1^2\right)}{n}}, \\
\mathrm{Var}\left(\left(1 - \frac{1}{m}\right) \mathrm{tr}\left(\hat{\Sigma}_2\right)\right)^{\frac{1}{2}} &\leq \sqrt{\frac{2\,\mathrm{tr}\left(\Sigma_2^2\right)}{m}}, \\
\mathrm{Var}\left(2\hat{T}\right)^{\frac{1}{2}} &= 2\mathrm{Var}\left(\hat{T}\right)^{\frac{1}{2}} \leq 2\sqrt{\mathrm{tr}(\Sigma_1 \Sigma_2)} \left(\sqrt{\frac{\nu}{2}} + \left(\frac{d^{\frac{3}{2}}}{2} + d\right) \nu\right),
\end{aligned}
\tag{114}
$$

where for the first term we used that $\|\delta\|^2$ is constant in $\|\hat{\mu}_1 - \hat{\mu}_2\|^2 = \|\delta\|^2 + L + Q$ and that $L$, $Q$ are uncorrelated. By Minkowski's inequality applied to the four summands of $\widehat{W}_2^2$,

$$
\begin{aligned}
\operatorname{Var}\left(\widehat{W}_2^2\right)^{\frac{1}{2}} &\leq \operatorname{Var}\left(\|\hat{\mu}_1 - \hat{\mu}_2\|^2\right)^{\frac{1}{2}} + \operatorname{Var}\left(\left(1 - \frac{1}{n}\right)\operatorname{tr}\left(\hat{\Sigma}_1\right)\right)^{\frac{1}{2}} + \operatorname{Var}\left(\left(1 - \frac{1}{m}\right)\operatorname{tr}\left(\hat{\Sigma}_2\right)\right)^{\frac{1}{2}} + \operatorname{Var}\left(2\hat{T}\right)^{\frac{1}{2}} \\
&\leq \sqrt{2\operatorname{tr}\left(\Sigma_\Delta^2\right) + 4\delta^T\Sigma_\Delta\delta} + \sqrt{\frac{2\operatorname{tr}\left(\Sigma_1^2\right)}{n}} + \sqrt{\frac{2\operatorname{tr}\left(\Sigma_2^2\right)}{m}} + 2\sqrt{\operatorname{tr}(\Sigma_1\Sigma_2)}\left(\sqrt{\frac{\nu}{2}} + \left(\frac{d^{\frac{3}{2}}}{2} + d\right)\nu\right),
\end{aligned}
\tag{115}
$$

which is the claim.

$\square$

*Proof of Theorem 4.4.* Let $M = \max(\|\Sigma_1\|, \|\Sigma_2\|)$ and $\sigma = 1/n + 1/m$. Note $\sigma \leq 2/3 < 1$ since $n, m \geq 3$, hence $\sigma \leq \sqrt{\sigma}$. We bound the three groups of terms of Theorem 4.3 separately by a constant times $\sqrt{\sigma}$ and add the bounds at the end.

**Bounding $\sqrt{2\operatorname{tr}(\Sigma_\Delta^2) + 4\delta^T\Sigma_\Delta\delta}$ :**

Since

$$
\Sigma_\Delta = \frac{\Sigma_1}{n} + \frac{\Sigma_2}{m} \preceq \frac{\|\Sigma_1\|}{n}I + \frac{\|\Sigma_2\|}{m}I \preceq \frac{M}{n}I + \frac{M}{m}I = M\sigma I,
\tag{116}
$$

we get $2\operatorname{tr}\left(\Sigma_\Delta^2\right) \leq 2dM^2\sigma^2$, and, applying $\Sigma_\Delta \preceq M\sigma I$ to the vector $\delta$,

$$
\begin{aligned}
4\delta^T\Sigma_\Delta\delta &\leq 4\delta^T(M\sigma I)\delta \\
&= 4M\sigma\|\delta\|^2.
\end{aligned}
\tag{117}
$$

Hence

$$
\begin{aligned}
\sqrt{2\operatorname{tr}\left(\Sigma_\Delta^2\right) + 4\delta^T\Sigma_\Delta\delta} &\leq \sqrt{2dM^2\sigma^2 + 4\|\delta\|^2M\sigma} \\
&\leq \sqrt{2d}M\sigma + 2\|\delta\|\sqrt{M\sigma} && \left(\sqrt{a+b} \leq \sqrt{a} + \sqrt{b}\right) \\
&\leq \left(\sqrt{2d}M + 2\|\delta\|\sqrt{M}\right)\sqrt{\sigma} && \left(\sigma \leq \sqrt{\sigma}\right).
\end{aligned}
\tag{118}
$$

**Bounding $\sqrt{\frac{2\operatorname{tr}(\Sigma_1^2)}{n}} + \sqrt{\frac{2\operatorname{tr}(\Sigma_2^2)}{m}}$.**

Since $\operatorname{tr}\left(\Sigma_i^2\right) = \sum_j \mu_j^2 \leq d\|\Sigma_i\|^2 \leq dM^2$ for the eigenvalues $\mu_1, ..., \mu_d \in [0, \|\Sigma_i\|]$ of $\Sigma_i$, and $1/n, 1/m \leq \sigma$,

$$
\begin{aligned}
\sqrt{\frac{2\operatorname{tr}\left(\Sigma_1^2\right)}{n}} + \sqrt{\frac{2\operatorname{tr}\left(\Sigma_2^2\right)}{m}} &\leq \sqrt{\frac{2dM^2}{n}} + \sqrt{\frac{2dM^2}{m}} \\
&= \sqrt{2d}M\left(\frac{1}{\sqrt{n}} + \frac{1}{\sqrt{m}}\right) \\
&\leq \sqrt{2d}M\left(\sqrt{\sigma} + \sqrt{\sigma}\right) \\
&= 2\sqrt{2d}M\sqrt{\sigma}.
\end{aligned}
\tag{119}
$$

**Bounding $2\sqrt{\operatorname{tr}(\Sigma_1\Sigma_2)}\left(\sqrt{\nu/2} + \left(d^{3/2}/2 + d\right)\nu\right)$.**

We first bound $\nu$. Since $n, m \geq 2d + 1 \geq 3$, we have $p = \lfloor (n-1)/2 \rfloor \geq (n-2)/2$, which is at least $n/4$ for $n \geq 4$, while $p = 1 \geq 3/4$ for $n = 3$. Hence $p \geq n/4$, and likewise $q \geq m/4$, so $\nu = 1/p + 1/q \leq 4/n + 4/m = 4\sigma$. Since $p, q \geq d$, also $\nu = 1/p + 1/q \leq 1/d + 1/d = 2/d \leq 2$. Therefore

$$\nu = \sqrt{\nu}\sqrt{\nu} \leq \sqrt{2}\sqrt{4\sigma} = 2\sqrt{2}\sqrt{\sigma}, \quad \sqrt{\nu/2} \leq \sqrt{2\sigma} \leq 2\sqrt{2}\sqrt{\sigma}, \tag{120}$$

and

$$\begin{aligned}
\sqrt{\nu/2} + \left(d^{3/2}/2 + d\right)\nu &\leq \sqrt{\nu/2} + \left(d^{3/2}/2 + d\right)2\sqrt{2}\sqrt{\sigma} && (\ \nu \leq 2\sqrt{2}\sqrt{\sigma}\ ) \\
&\leq 2\sqrt{2}\sqrt{\sigma} + \left(d^{3/2}/2 + d\right)2\sqrt{2}\sqrt{\sigma} && (\ \sqrt{\nu/2} \leq 2\sqrt{2}\sqrt{\sigma}\ ) \\
&= \left(1 + d^{3/2}/2 + d\right)2\sqrt{2}\sqrt{\sigma}.
\end{aligned} \tag{121}$$

Moreover

$$\begin{aligned}
\operatorname{tr}(\Sigma_1 \Sigma_2) &\leq d \|\Sigma_1\| \|\Sigma_2\| && \text{by (88)} \\
&\leq d M^2 && (\ \|\Sigma_i\| \leq M\ ).
\end{aligned} \tag{122}$$

Hence

$$\begin{aligned}
2\sqrt{\operatorname{tr}(\Sigma_1 \Sigma_2)}\left(\sqrt{\nu/2} + \left(d^{3/2}/2 + d\right)\nu\right) &\leq 2\sqrt{d}M\left(1 + d^{3/2}/2 + d\right)2\sqrt{2}\sqrt{\sigma} \\
&= 4\sqrt{2d}M\left(1 + d^{3/2}/2 + d\right)\sqrt{\sigma}.
\end{aligned} \tag{123}$$

**Conclusion.** Inserting the three bounds into Theorem 4.3 gives

$$\begin{aligned}
\operatorname{Var}\left(\widehat{W}_2^2\right)^{\frac{1}{2}} &\leq \sqrt{2\operatorname{tr}(\Sigma_\Delta^2) + 4\delta^T \Sigma_\Delta \delta} + \sqrt{\frac{2\operatorname{tr}(\Sigma_1^2)}{n}} + \sqrt{\frac{2\operatorname{tr}(\Sigma_2^2)}{m}} + 2\sqrt{\operatorname{tr}(\Sigma_1 \Sigma_2)}\left(\sqrt{\nu/2} + \left(d^{3/2}/2 + d\right)\nu\right) \\
&\leq \left(\sqrt{2d}M + 2\|\delta\|\sqrt{M}\right)\sqrt{\sigma} + 2\sqrt{2d}M\sqrt{\sigma} + 4\sqrt{2d}M\left(1 + d^{3/2}/2 + d\right)\sqrt{\sigma} \\
&= C\sqrt{\sigma},
\end{aligned} \tag{124}$$

with $C := \sqrt{2d}M + 2\|\delta\|\sqrt{M} + 2\sqrt{2d}M + 4\sqrt{2d}M\left(1 + d^{3/2}/2 + d\right)$, which depends only on $d$, $M$ and $\|\delta\|$. Squaring gives $\operatorname{Var}\left(\widehat{W}_2^2\right) \leq C^2\sigma$, i.e. $\operatorname{Var}\left(\widehat{W}_2^2\right) \lesssim 1/n + 1/m$. Since $\widehat{W}_2^2$ is unbiased (Theorem 4.2), $\mathbb{E}\left[\widehat{W}_2^2\right] = W_2^2(P, Q)$, hence

$$\mathbb{E}\left[\left(\widehat{W}_2^2 - W_2^2(P, Q)\right)^2\right] = \mathbb{E}\left[\left(\widehat{W}_2^2 - \mathbb{E}\left[\widehat{W}_2^2\right]\right)^2\right] = \operatorname{Var}\left(\widehat{W}_2^2\right) \leq C^2\sigma. \tag{125}$$

Taking square roots, $\left\|\widehat{W}_2^2 - W_2^2(P, Q)\right\|_{L^2} \leq C\sqrt{\sigma} = C\sqrt{1/n + 1/m} \to 0$ as $n, m \to \infty$, that is, $\widehat{W}_2^2 \to W_2^2(P, Q)$ in $L^2$ at rate $\sqrt{1/n + 1/m}$. $\square$

## A.5 Variance reduction for $\widehat{W}_2^2$

Up until now, we have shown unbiasedness of the simpler estimator $\hat{T}_0 = \sum_{j=1}^d c_j a_j \ell_j$: Using $\mathbb{E}_U\left[\ell_j\right] = \varphi_j(H)$ (35), one obtains with $C := \Sigma_1^{1/2} \Sigma_2 \Sigma_1^{1/2}$

$$
\begin{aligned}
\mathbb{E}\left[\hat{T}_0\right] &= \sum_j c_j a_j \ \mathbb{E}\left[\varphi_j(H)\right] && (\ \mathbb{E}_U\left[\ell_j\right] = \varphi_j(H)\ ) \\
&= \sum_j c_j a_j \gamma_{p,j} \gamma_{q,j} \varphi_j(C) && \text{Lemma 1.13} \\
&= \sum_j c_j \varphi_j(C) && (\ a_j \gamma_{p,j} \gamma_{q,j} = 1\ ) \\
&= \sum_j \psi_j(C) && (\ \psi_j = c_j \varphi_j\ ,\ \text{Definition 1.4}\ ) \\
&= \operatorname{tr}\left(C^{1/2}\right) && \text{Lemma 1.10} \\
&= T(\Sigma_1, \Sigma_2).
\end{aligned}
\tag{126}
$$

The modified estimator is the sum $\hat{T}_b = \hat{T}_0 + bD$ of $\hat{T}_0$ and a weighted control term $D = \operatorname{tr}\left(H^{1/2}\right) - \sum_j c_j \ell_j$, where $b = 1$ gives the final estimator $\hat{T}_1 = \hat{T}$. The law of total variance decomposes the variance into two parts

$$
\operatorname{Var}\left(\hat{T}_b\right) = \operatorname{Var}_H\left(\mathbb{E}_U\left[\hat{T}_b\right]\right) + \mathbb{E}_H\left[\operatorname{Var}_U\left(\hat{T}_b\right)\right] \tag{127}
$$

and the purpose of $D$ is to reduce the latter. Since $\mathbb{E}_U[D] = 0$, the rotation-averaged estimator does not depend on $b$ as $\mathbb{E}_U\left[\hat{T}_b\right] = \sum_{j=1}^{d} c_j a_j \varphi_j(H)$. Hence $b$ affects only the second term of the decomposition. With $\hat{T}_b = \hat{T}_0 + bD$ we have

$$
\begin{aligned}
V(b) &:= \mathbb{E}_H\left[\operatorname{Var}_U\left(\hat{T}_b\right)\right] \\
&= \mathbb{E}_H\left[\operatorname{Var}_U\left(\hat{T}_0\right)\right] + 2b\mathbb{E}_H\left[\operatorname{Cov}_U\left(\hat{T}_0, D\right)\right] + b^2 \ \mathbb{E}\left[D^2\right] \\
V'(b) &= 2\mathbb{E}_H\left[\operatorname{Cov}_U\left(\hat{T}_0, D\right)\right] + 2b \ \mathbb{E}\left[D^2\right] \\
V'(b^*) = 0 \quad &\Longrightarrow \quad b^* = -\mathbb{E}_H \frac{\left[\operatorname{Cov}_U\left(\hat{T}_0, D\right)\right]}{\mathbb{E}[D^2]}
\end{aligned}
\tag{128}
$$

The formula for $b^*$ requires $\mathbb{E}[D^2] > 0$. If $D = 0$ almost surely (for example for $d = 1$), then $\hat{T}_b = \hat{T}_0$ for every $b$. In practice, $b^*$ is unknown. In our experiment, cf. the numerical check below, we found $b^* \approx 1$, and estimating $b$ from a pilot batch of draws did not reduce the variance further compared to fixing $b = 1$, so we use $b = 1$. Since $\mathbb{E}_U[D \mid H] = 0$, $\hat{T}_b$ is exactly unbiased for every fixed $b$.

**Numerical check.** We compared $\hat{T}_1 = \hat{T}$ with $\hat{T}_0$ on synthetic Gaussians with $d \in \{2, 4, 8, 16, 32, 64\}$, $n = m \in \{2d + 1, 5d, 20d\}$, four covariance shapes (isotropic or stretched, with random or aligned eigenvectors) and equal or distant means (400 data sets with 32 rotations each). In all 72 settings, the observed mean error of both estimators was near zero (below 3 standard errors). The control term $D$ removed about 92% of the variance caused by the random rotation ($V(1)/V(0) \leq 0.081$, median $7 \cdot 10^{-4}$), and $b^*$ lay in $[0.87, 1.13]$. Since $D$ cannot reduce the part of the variance that comes from the data, the total variance of $\hat{T}$ was reduced by 75% in the median (range 0% to 98%), most strongly for large $n/d$ and stretched covariances, where the rotation makes up most of the variance. In 71 of the 72 settings, the 95% bootstrap interval of the variance ratio lies below 1. Fitting $b$ from the data gave no further gain over $b = 1$. At $d = 2048$ and $n = m = 4097$ (30 data sets) the reduction was 74% (95% CI 55% to 87%) for isotropic and 90% (95% CI 81% to 94%) for stretched covariances. For $\widehat{W}_2^2$ the variance was reduced by 87% in the median for equal means, but only by about 6% for distant means ($\|\delta\|^2 = 10d$), where $\|\hat{\mu}_1 - \hat{\mu}_2\|^2$ dominates.

## A.6 Misc

**Lemma 1.24.** *Let $X_1, ..., X_n$ be i.i.d. $\mathcal{N}_d(\mu, \Sigma)$ and*

$$\xi_k = \frac{X_1 + ... + X_k - kX_{k+1}}{\sqrt{k(k+1)}}, \quad k = 1, ..., n-1. \tag{129}$$

*Then $\xi_1, ..., \xi_{n-1}$ are i.i.d. $\mathcal{N}_d(0, \Sigma)$.*

*Proof.* Write $\xi_k = \sum_i h_{ki} X_i$ with $h_{ki} = \frac{1}{\sqrt{k(k+1)}}$ for $i \leq k$, $h_{k,k+1} = -\frac{k}{\sqrt{k(k+1)}}$, and $h_{ki} = 0$ otherwise. The vector $(\xi_1, ..., \xi_{n-1})$ is a linear function of the Gaussian vector $(X_1, ..., X_n)$, hence jointly Gaussian. Moreover $\sum_i h_{ki} = 0$, so $\xi_k = \sum_i h_{ki}(X_i - \mu)$ and in particular $\mathbb{E}[\xi_k] = 0$. Since $\mathbb{E}\left[(X_i - \mu)(X_j - \mu)^T\right] = \delta_{ij}\Sigma$, $\text{Cov}(\xi_k, \xi_l) = \left(\sum_i h_{ki} h_{li}\right)\Sigma$. The rows are orthonormal: $\sum_i h_{ki}^2 = \frac{k+k^2}{k(k+1)} = 1$. For $k < l$, $h_l$ is constant ($= \frac{1}{\sqrt{l(l+1)}}$) on the indices $i \leq k+1 \leq l$, which contain the support of $h_k$, so $\sum_i h_{ki} h_{li} = \frac{\sum_i h_{ki}}{\sqrt{l(l+1)}} = 0$.Thus $\text{Cov}(\xi_k, \xi_l) = \delta_{kl}\Sigma$, i.e. $\xi_k$ and $\xi_l$ are uncorrelated for $k \neq l$. Since $(\xi_1, ..., \xi_{n-1})$ is jointly Gaussian, the vectors $\xi_1, ..., \xi_{n-1}$ are therefore independent, and each is $\mathcal{N}_d(0, \Sigma)$. □ □

# B Additional experimental results

## B.1 Runtime

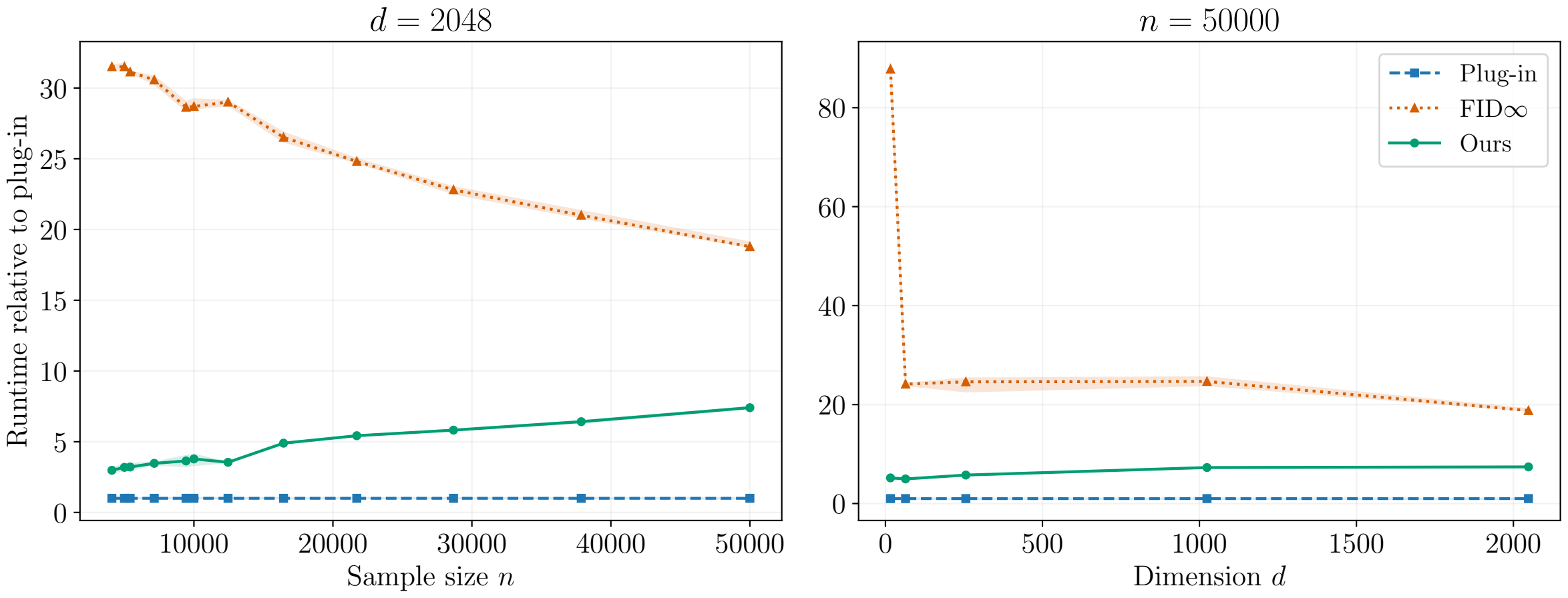

Figure 4: Runtime relative to the plug-in estimator against $n$ for $d = 2048$ (left) and against $d$ for $n = 50000$ (right). Lines show the median and bands the interquartile range over the 10 repetitions. The runs for $n = 50000$ and for the smaller $n$ were executed on different CPU models.

Table 1 lists the median runtimes behind the runtime paragraph of Section 5.

Table 1: Median runtime in seconds over 10 repetitions on 8 CPU cores of shared AMD EPYC 7352 cluster nodes, and ratios of the medians. $\mathrm{FID}_\infty$ uses a minimum subset size of $n/10$. At $d = 256$ the timings of our estimator and of $\mathrm{FID}_\infty$ vary strongly between repetitions.

| $d$ | $n$ | Plug-in (s) | $\mathrm{FID}_\infty$ (s) | Ours (s) | Ours / plug-in | $\mathrm{FID}_\infty$ / ours |
|---:|---:|---:|---:|---:|---:|---:|
| 16 | 5000 | 0.00122 | 0.0986 | 0.00404 | 3.31 | 24.4 |
| 16 | 10000 | 0.00218 | 0.192 | 0.00926 | 4.24 | 20.8 |
| 16 | 50000 | 0.0108 | 0.949 | 0.0560 | 5.18 | 16.9 |
| 64 | 5000 | 0.00443 | 0.135 | 0.0186 | 4.20 | 7.27 |
| 64 | 10000 | 0.00836 | 0.243 | 0.0410 | 4.91 | 5.93 |
| 64 | 50000 | 0.0494 | 1.19 | 0.246 | 4.97 | 4.85 |
| 256 | 5000 | 0.0299 | 13.0 | 0.701 | 23.4 | 18.5 |
| 256 | 10000 | 0.0452 | 15.0 | 1.39 | 30.8 | 10.8 |
| 256 | 50000 | 0.191 | 4.71 | 1.10 | 5.76 | 4.27 |
| 1024 | 5000 | 0.342 | 41.0 | 1.85 | 5.42 | 22.2 |
| 1024 | 10000 | 0.449 | 24.0 | 1.98 | 4.41 | 12.1 |
| 1024 | 50000 | 1.16 | 28.7 | 8.47 | 7.27 | 3.39 |
| 2048 | 5000 | 2.52 | 79.3 | 8.03 | 3.19 | 9.88 |
| 2048 | 10000 | 2.78 | 79.7 | 10.5 | 3.78 | 7.58 |
| 2048 | 50000 | 5.32 | 100 | 39.4 | 7.41 | 2.54 |

Table 2: Median runtime in seconds over 10 repetitions at $d = 2048$ on 8 CPU cores of AMD EPYC 7352 nodes, and ratios of the medians. $\mathrm{FID}_\infty$ uses a minimum subset size of $n/10$ (409 for $n = 4097$). At $n = 9433$ the timings of our estimator vary between repetitions.

| $n$ | Plug-in (s) | $\mathrm{FID}_\infty$ (s) | Ours (s) | Ours / plug-in | $\mathrm{FID}_\infty$ / ours |
|---:|---:|---:|---:|---:|---:|
| 4097 | 2.634 | 82.99 | 7.849 | 2.979 | 10.57 |
| 5000 | 2.517 | 79.29 | 8.028 | 3.190 | 9.877 |
| 5410 | 2.621 | 81.61 | 8.422 | 3.214 | 9.690 |
| 7144 | 2.637 | 80.64 | 9.157 | 3.472 | 8.806 |
| 9433 | 2.808 | 80.42 | 10.23 | 3.642 | 7.864 |
| 10000 | 2.777 | 79.70 | 10.51 | 3.784 | 7.583 |
| 12455 | 2.945 | 85.43 | 10.44 | 3.545 | 8.184 |
| 16447 | 3.275 | 86.82 | 16.04 | 4.898 | 5.413 |
| 21717 | 3.437 | 85.27 | 18.64 | 5.424 | 4.574 |
| 28676 | 3.991 | 91.02 | 23.23 | 5.819 | 3.919 |
| 37866 | 4.578 | 96.17 | 29.38 | 6.417 | 3.273 |
| 50000 | 5.324 | 100.0 | 39.43 | 7.406 | 2.537 |

## B.2 Standard deviation

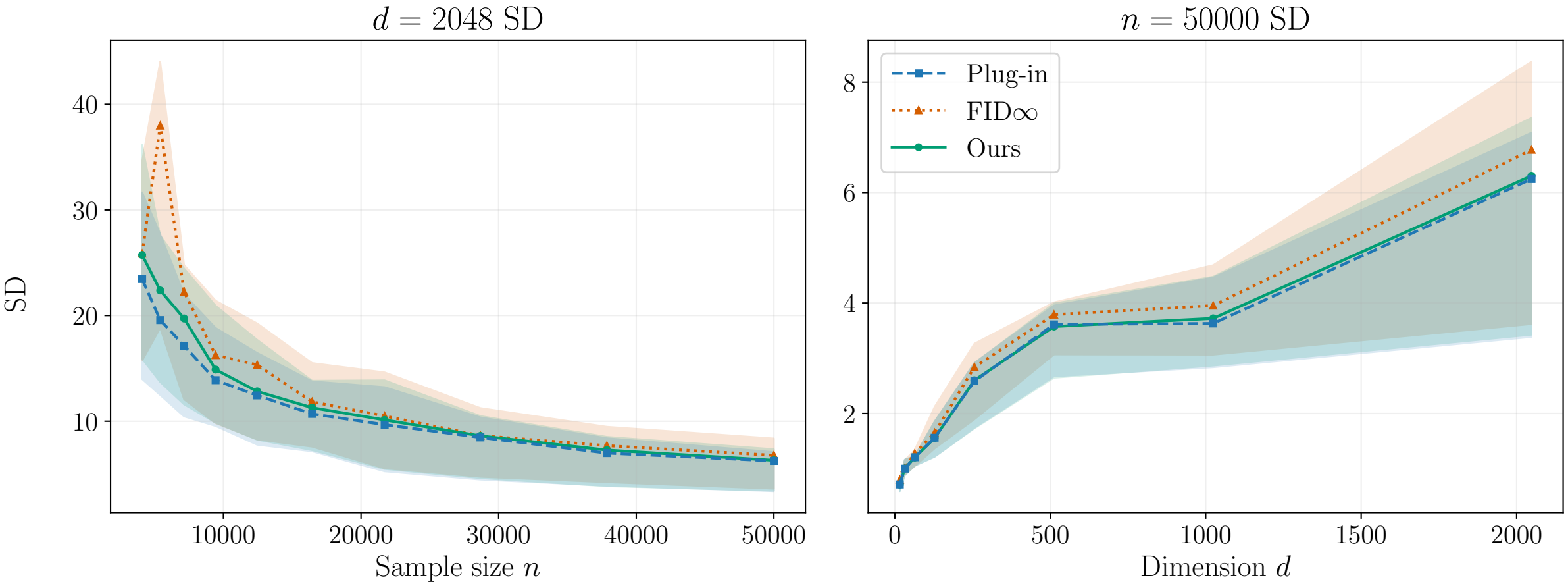

Figure 5: Standard deviation of the error against $n$ for $d = 2048$ (left) and against $d$ for $n = 50000$ (right). Lines show the median and bands the interquartile range over the 10 parameter sets.

Table 3 lists the standard deviation of the error of the three estimators for the smallest, a medium and the largest sample size.

Table 3: Standard deviation of the error over 50 repetitions, median over the 10 parameter sets. The last two columns are ratios of these medians.

| $d$ | $n$ | Plug-in | $\mathrm{FID}_\infty$ | Ours | Ours / plug-in | Ours / $\mathrm{FID}_\infty$ |
|---:|---:|---:|---:|---:|---:|---:|
| 16 | 4097 | 2.32 | 2.67 | 2.31 | 1.00 | 0.87 |
| 32 | 4097 | 3.57 | 3.98 | 3.59 | 1.01 | 0.90 |
| 64 | 4097 | 4.05 | 4.75 | 4.07 | 1.00 | 0.86 |
| 128 | 4097 | 5.74 | 6.5 | 5.73 | 1.00 | 0.88 |
| 256 | 4097 | 8.62 | 9.92 | 9.02 | 1.05 | 0.91 |
| 512 | 4097 | 11 | 13.5 | 11.9 | 1.09 | 0.88 |
| 1024 | 4097 | 13.3 | 15 | 15 | 1.13 | 1.00 |
| 2048 | 4097 | 23.5 | 25.9 | 25.7 | 1.10 | 1.00 |
| 16 | 9433 | 1.63 | 1.95 | 1.63 | 1.00 | 0.84 |
| 32 | 9433 | 2.36 | 2.45 | 2.39 | 1.01 | 0.97 |
| 64 | 9433 | 2.85 | 3.12 | 2.87 | 1.01 | 0.92 |
| 128 | 9433 | 3.49 | 4.11 | 3.48 | 1.00 | 0.85 |
| 256 | 9433 | 4.94 | 6 | 4.95 | 1.00 | 0.82 |
| 512 | 9433 | 8.09 | 9.1 | 8.19 | 1.01 | 0.90 |
| 1024 | 9433 | 8.38 | 9.32 | 8.73 | 1.04 | 0.94 |
| 2048 | 9433 | 13.9 | 16.3 | 14.9 | 1.07 | 0.92 |
| 16 | 50000 | 0.716 | 0.799 | 0.714 | 1.00 | 0.89 |
| 32 | 50000 | 1 | 1.01 | 1 | 1.00 | 1.00 |
| 64 | 50000 | 1.21 | 1.28 | 1.2 | 1.00 | 0.94 |
| 128 | 50000 | 1.56 | 1.65 | 1.56 | 1.00 | 0.94 |
| 256 | 50000 | 2.58 | 2.84 | 2.6 | 1.01 | 0.92 |
| 512 | 50000 | 3.61 | 3.79 | 3.57 | 0.99 | 0.94 |
| 1024 | 50000 | 3.63 | 3.95 | 3.72 | 1.03 | 0.94 |
| 2048 | 50000 | 6.25 | 6.77 | 6.3 | 1.01 | 0.93 |